\documentclass[11pt,a4paper]{article}
\usepackage[T1]{fontenc}
\usepackage[utf8]{inputenc}
\usepackage{lmodern,amsmath,amssymb,amsthm,mathtools}
\usepackage[margin=26mm,headheight=15pt]{geometry}
\usepackage{microtype,enumitem,booktabs,xcolor}
\usepackage[normalem]{ulem}
\usepackage[hidelinks]{hyperref}
\usepackage[nameinlink,noabbrev,capitalize]{cleveref}
\setlist{topsep=4pt,itemsep=2pt,parsep=0pt}
\allowdisplaybreaks[1]
\numberwithin{equation}{section}
\newtheorem{theorem}{Theorem}[section]
\newtheorem{conj}[theorem]{Conjecture}
\newtheorem{claim}[theorem]{Claim}
\crefname{conj}{Conjecture}{Conjectures}
\crefname{claim}{Claim}{Claims}
\newtheorem{lemma}[theorem]{Lemma}
\newtheorem{proposition}[theorem]{Proposition}
\newtheorem{corollary}[theorem]{Corollary}
\theoremstyle{remark}

\newcommand{\F}{\mathcal F}
\newcommand{\G}{\mathcal G}
\newcommand{\HH}{\mathcal H}
\newcommand{\PP}{\mathcal P}

\makeatletter

\newcommand{\revise@mathstrike}[2]{\hbox{\sout{$\m@th#1#2$}}}
\long\def\revise@oldtext#1\revise@startdisplay{%
  \sout{#1}%
  \@ifnextchar\@nil{\@gobble}{\revise@display}}
\long\def\revise@display#1\revise@enddisplay{%
  \[{\let\label\@gobble\revise@mathstrike\displaystyle{#1}}\]%
  \revise@oldtext}
\ExplSyntaxOn
\cs_new_protected:Npn \revise@strikeprose #1
  {
    \tl_set:Nn \l_tmpa_tl {#1}
    \regex_replace_all:nnN { \c{\x{5B}} | \c{begin} \cB. equation \*? \cE. }
      { \c{revise@startdisplay} } \l_tmpa_tl
    \regex_replace_all:nnN { \c{\x{5D}} | \c{end} \cB. equation \*? \cE. }
      { \c{revise@enddisplay} } \l_tmpa_tl
    \exp_after:wN \revise@oldtext \l_tmpa_tl \revise@startdisplay \@nil
  }
\ExplSyntaxOff
\DeclareRobustCommand{\ccr}[2]{%
  \textcolor{gray}{%
    \addto@hook\UL@hook{\UL@hrest}
    \ifmmode\mathpalette\revise@mathstrike{#1}\else\revise@strikeprose{#1}\fi}\ %
  \textcolor{blue}{#2}%
}

\makeatother

\hypersetup{pdftitle={Solution of the Erd\H os--Kleitman matching problem}}
\title{Solution of the Erdős–Kleitman matching problem for large matchings}
\author{Cheng Chi\footnote{School of Mathematical Sciences, Shanghai Jiao Tong University, 800 Dongchuan Road, Shanghai 200240, China.
    Email: {\tt chengchi@sjtu.edu.cn}.
    Supported by National Key R\&D Program of China under grant No. 2022YFA1006400 and National Natural Science Foundation of China No. 12571376.
    } \quad
  Andrey Kupavskii\footnote{Moscow Institute of Physics and Technology, St. Petersburg State University, Innopolis University, Russia; Email: {\tt kupavskii@ya.ru}} \quad
Georgy Sokolov\footnote{Moscow Institute of Physics and Technology, Caucasus Mathematical Center of Adyghe State University, Innopolis University, Russia; Email: {\tt sokolov.gm@phystech.edu}} \quad
Yan Wang\footnote{School of Mathematical Sciences, Shanghai Jiao Tong University, 800 Dongchuan Road, Shanghai 200240, China.
    Email: {\tt yan.w@sjtu.edu.cn}.
    Supported by National Key R\&D Program of China under grant No. 2022YFA1006400, National Natural Science Foundation of China under grant No. 12571376.
    }
}
\date{06 December 2026}
\begin{document}
\maketitle

\begin{abstract}
  In 1968, Kleitman studied the maximum size $e(n,s)$ of a family of subsets of an $n$-element set with no $s$ pairwise disjoint members, a problem suggested by Erd\H{o}s.
  This Erd\H{o}s--Kleitman matching problem is the non-uniform analogue of the well-known Erd\H{o}s matching conjecture.
  We determine $e(n,s)$ for all $n$, provided $s$ is sufficiently large in terms of $n/s$.
  Writing $n=ms+c$ with $0\le c<s$, we show that the maximum is attained by one of $m+2$ explicit families, each defined by a two-valued weight function, and that up to relabelling these are the only extremal families.
  In particular, this confirms the Frankl--Kupavskii meta-conjecture in a strong sense and proves a conjecture of Chi and Wang.
\end{abstract}

\section{Introduction}
\label{sec:introduction}

Write $[n]\coloneqq\{1,\ldots,n\}$, and let $\binom{X}{r}$ denote the family of all $r$-element subsets of a set $X$.
A \emph{matching} in a family $\mathcal{F}$ is a collection of pairwise disjoint members of $\mathcal{F}$, and the \emph{matching number} $\nu(\mathcal{F})$ is the maximum size of a matching in $\mathcal{F}$.
In 1965, Erd\H{o}s~\cite{Erdos1965} asked for the maximum size of a family $\mathcal{G}\subseteq\binom{[n]}{r}$ with $\nu(\mathcal{G})<s$, where $r,s\ge2$ and $n\ge rs$.
The Erd\H{o}s matching conjecture (EMC, for short) asserts that every such family satisfies
\[
  |\mathcal{G}|\le\max\left\{\binom{rs-1}{r},\,\binom{n}{r}-\binom{n-s+1}{r}\right\},
\]
where the two terms are the sizes of the clique family $\binom{[rs-1]}{r}$ and the cover family $\{E\in\binom{[n]}{r}:E\cap[s-1]\ne\emptyset\}$, respectively.
This conjecture generalizes the Erd\H{o}s--Ko--Rado theorem~\cite{ErdosKoRado1961} ($s=2$), and was proved for $r=2$ by Erd\H{o}s and Gallai~\cite{ErdosGallai1959} and for $r=3$ by Frankl~\cite{Frankl2017Triple}, remaining open in general for $r\ge4$.
In \cite{FK21} Frankl and Kupavskii proved the conjecture for $n \geq \frac{5}{3}rk$ and $r \geq r_0$.
Recently, Chi, Sun and Wang~\cite{CSW} proved the conjecture for every integer $r\ge3$ whenever $s$ is sufficiently large in terms of $r$.

In this paper, we study the non-uniform analogue of the Erd\H{o}s matching conjecture, known as the \emph{Erd\H{o}s--Kleitman matching problem}.
For integers $n\ge0$ and $s\ge1$, define
\[
  e(n,s)\coloneqq\max\{|\mathcal{F}|:\mathcal{F}\subseteq2^{[n]},\ \nu(\mathcal{F})<s\}.
\]
The problem of determining $e(n,s)$ was suggested by Erd\H{o}s and initiated by Kleitman~\cite{Kleitman}, who showed that
\[
  e(ms-1,s)=\sum_{j=m}^{ms-1}\binom{ms-1}{j}
  \text{ and }
  e(ms,s)=2e(ms-1,s)
\]
for all integers $m,s\ge1$.
The first value is attained by all subsets of size at least $m$, and the second by \emph{doubling} this family, that is, adjoining a new element $x$ to the ground set and including both $E$ and $E\cup\{x\}$ for every set $E$ in the original family.
Both $e(n,s)$ and the extremal families depend heavily on the remainder of $n$ modulo $s$.
Throughout the rest of the paper, assume $n\ge s\ge2$ and write $n=ms+c$, where $m=\lfloor n/s\rfloor$ and $0\le c<s$.
Also set $\ell\coloneqq s-c$ so that $n=(m+1)s-\ell$.
The value of $e(n,s)$ is known for $m=1$~\cite{Kleitman,FK} and for $m=2$~\cite{KSm=2}.
For $2s<n<3s$ and $s\ge3$, Kupavskii and Sokolov~\cite{KSm=2} also classified the shifted extremal families.
For $m\ge3$, the problem remains open in general.

A natural way to build families with no $s$-matching is via vertex weights.
For a function $w\colon[n]\to\mathbb R_{\ge0}$, define the \emph{weighted majority family} with threshold $1$ by
\[
  \mathcal{F}(w)\coloneqq\left\{E\subseteq[n]:\sum_{v\in E}w(v)\ge1\right\}.
\]
If $\sum_{v\in[n]}w(v)<s$, then $\nu(\mathcal{F}(w))<s$ since any $s$ pairwise disjoint members would have total weight at least $s$.
Our $m+2$ candidate extremal families are weighted majority families with at most two distinct vertex weights.
First, for each integer $0\le k\le m$, set $a_k\coloneqq ms-kc-1=(m-k)s+k\ell-1$, and for each subset $A_k\subseteq[n]$ with $|A_k|=a_k$, define
\begin{equation}\label{eq:models-H}
  \mathcal{H}^k(m,s,\ell;A_k)\coloneqq\{E\subseteq[n]:k|E|+|E\cap A_k|\ge m(k+1)\},
\end{equation}
and write $\mathcal{H}^k(m,s,\ell)\coloneqq\mathcal{H}^k(m,s,\ell;[a_k])$.
Assigning weight $1/m$ to each element of $A_k$ and weight $k/(m(k+1))$ to each element outside $A_k$ yields $\mathcal{H}^k(m,s,\ell;A_k)$ with total weight $s-1/(m(k+1))<s$, so $\nu(\mathcal{H}^k(m,s,\ell;A_k))<s$.
Next, for each subset $B\subseteq[n]$ with $|B|=\ell-1$, define
\begin{equation}\label{eq:models-P}
  \mathcal{P}(m,s,\ell;B)\coloneqq\{E\subseteq[n]:|E|+|E\cap B|\ge m+1\},
\end{equation}
and write $\mathcal{P}(m,s,\ell)\coloneqq\mathcal{P}(m,s,\ell;[\ell-1])$.
Assigning weight $2/(m+1)$ to each element of $B$ and weight $1/(m+1)$ to each element outside $B$ yields $\mathcal{P}(m,s,\ell;B)$ with total weight $(n+\ell-1)/(m+1)=s-1/(m+1)<s$, so $\nu(\mathcal{P}(m,s,\ell;B))<s$.
When the parameters $m,s,\ell$ are fixed and clear from context, we abbreviate $\mathcal{H}^k(m,s,\ell;A_k)$ and $\mathcal{H}^k(m,s,\ell)$ to $\mathcal{H}^k(A_k)$ and $\mathcal{H}^k$, respectively, and similarly abbreviate $\mathcal{P}(m,s,\ell;B)$ and $\mathcal{P}(m,s,\ell)$ to $\mathcal{P}(B)$ and $\mathcal{P}$.
We call $A_k$ a \emph{center} of $\mathcal{H}^k(A_k)$ and $B$ a center of $\mathcal{P}(B)$.

Motivated by the weighted description of $\mathcal{P}$, Frankl and Kupavskii~\cite{FK} proposed the following meta-conjecture.

\begin{conj}[Frankl--Kupavskii~\cite{FK}]\label{conj:FK-meta}
  For all integers $n\ge s\ge2$, there exists a function $w\colon[n]\to\mathbb R_{\ge0}$ with $\sum_{v\in[n]}w(v)<s$ such that $e(n,s)=|\mathcal{F}(w)|$.
\end{conj}

Frankl and Kupavskii~\cite{FK} introduced the family $\mathcal{P}(m,s,\ell)$ and proved that $e((m+1)s-\ell,s)=|\mathcal{P}(m,s,\ell)|$ if $s\ge(m+3)\ell+3$ or if $\ell=2$ and $s\ge5$.
They conjectured that $\mathcal{P}(m,s,\ell)$ remains extremal throughout $1\le\ell\le\lceil s/2\rceil$.
For every fixed $m\ge3$ and sufficiently large $s$, Kupavskii and Sokolov~\cite{KSMore} proved the conjecture for $1\le \ell\le(1/2-o(1))s$.
Independently, Chi and Wang~\cite{CW0} showed that the conjecture holds in the larger range $1\le \ell\le ((m+1)/(2m+1)-o(1))s$.
Subsequently, Kupavskii and Sokolov independently observed that the same range for general $m$ follows from a straightforward refinement of the estimates in their original proof.

At the other end of the remainder range, Kupavskii and Sokolov~\cite{KS} determined $e(ms+c,s)$ and the shifted extremal families for fixed $m\ge2$ and fixed $c\ge1$ when $s\ge s_0(m,c)$ ($\mathcal{H}^0$ and $\mathcal{H}^1$ for $c=1$, and $\mathcal{H}^1$ for $c\ge2$).
Based on their solution for $m=2$~\cite{KSm=2}, they conjectured that $e(ms+c,s)$ is always attained by one of the four families $\mathcal{H}^0,\mathcal{H}^1,\mathcal{H}^m,\mathcal{P}$.
Chi and Wang~\cite{CW1} showed that this four-family list is incomplete for every $m\ge3$ as $\mathcal{H}^{m-1}$ can exceed all four candidates.
In the same paper, they also proved the unique extremality of $\mathcal{H}^m$ for $\beta_m s^{(m-1)/m}\le c\le\delta_m s$.
Subsequently, Chi and Wang~\cite{CW2} introduced the full list $\mathcal{H}^0,\ldots,\mathcal{H}^m$ and proved the unique extremality of each $\mathcal{H}^k$ ($1\le k\le m-1$) on the range $\beta_{m,k}s^{(k-1)/k}\le c\le\alpha_{m,k}s^{k/(k+1)}$ for some constants $\alpha_{m,k}$ and $\beta_{m,k}$.
Their conjecture includes the following formula for the extremal value.

\begin{conj}[Chi--Wang~\cite{CW2}]\label{conj:CW}
  For all integers $m\ge1$, $s\ge2$ and $0\le c<s$, with $\ell=s-c$, we have
  \[
    e(ms+c,s)=\max\bigl\{\max_{0\le k\le m}|\mathcal{H}^k(m,s,\ell)|,\,|\mathcal{P}(m,s,\ell)|\bigr\}.
  \]
\end{conj}

Our main theorem proves the formula in \cref{conj:CW} for every fixed $m\ge3$ and all sufficiently large $s$, and characterizes all extremal families in this range.

\begin{theorem}\label{thm:main}
  For every fixed integer $m\ge3$, there exists an integer $s_0=s_0(m)$ such that the following holds for all integers $s\ge s_0$ and $0\le c<s$.
  With $\ell=s-c$, we have
  \[
    e(ms+c,s)=\max\bigl\{\max_{0\le k\le m}|\mathcal{H}^k(m,s,\ell)|,\,|\mathcal{P}(m,s,\ell)|\bigr\}.
  \]
  Moreover, a family $\mathcal{F}\subseteq2^{[ms+c]}$ with $\nu(\mathcal{F})<s$ is extremal if and only if it is a relabelled copy of a candidate attaining this maximum.
\end{theorem}

In particular, \cref{thm:main} resolves \cref{conj:FK-meta} in this range, since every extremal family admits one of the $m+2$ weight representations above up to relabelling.
Together with the known cases $m=1,2$~\cite{Kleitman,FK,KSm=2}, this verifies \cref{conj:FK-meta} for every fixed $m\ge1$ and all sufficiently large $s$.
In doing so, \cref{thm:main} resolves the two main regimes left open by~\cite{FK,KS,KSMore,CW0,CW1,CW2}.
In the sublinear transition regime $c=\Theta(s^{k/(k+1)})$ ($1\le k\le m-1$), $\mathcal{H}^k$ and $\mathcal{H}^{k+1}$ compete, while in the intermediate linear regime, $\mathcal{H}^m$ and $\mathcal{P}$ compete on layer $m$.
It also classifies all non-shifted extremal families for fixed $c$.
For fixed $m\ge3$, our proof also covers the cases with $c\to\infty$ previously treated by Chi and Wang~\cite{CW1,CW2}.
In the linear range, we use the stability results of Chi, Sun, and Wang~\cite{CSW} to recover the formula $e(n,s)=|\mathcal P|$ in the ranges treated by Kupavskii and Sokolov~\cite{KSMore} and Chi and Wang~\cite{CW0}.

We now outline the proof of \cref{thm:main}, which splits into three regimes according to the growth of $c$.
For bounded $c$, we build on the shifted classification of Kupavskii and Sokolov~\cite{KS} for $c\ge1$.
Our inverse-shifting lemma shows that any family with no $s$-matching that shifts to one of these extremal families is already a relabelled copy of it.
For $c=0$, we replace the empty set by a missing singleton if necessary and reduce to $c=1$ by doubling.

The most delicate regime is growing sublinear $c$ ($c\to\infty$ and $c=o(s)$), where $\mathcal{H}^k$ gives way to $\mathcal{H}^{k+1}$ across the transition scale $c=\Theta(s^{k/(k+1)})$ ($1\le k\le m-1$).
Here we develop the interpolation ideas from the $m=2$ proof of Kupavskii and Sokolov~\cite{KSm=2} and combine them with stability around each candidate.
Given an extremal family $\mathcal{F}$, we choose an $a_k$-set $A$ containing as many $m$-element members of $\mathcal{F}$ as possible and let $S$ consist of the vertices of high degree among these $m$-sets.
In the transition regime $c=\Theta(s^{k/(k+1)})$, matching and averaging arguments show that, after passing to a subsequence, $d=a_k-|S|$ satisfies either $d=o(c)$ or $d=c+o(c)$.
Local stability then forces $d=0$ and $\mathcal{F}=\mathcal{H}^k(A)$ in the first case, and $d=c$ and $\mathcal{F}=\mathcal{H}^{k+1}(S)$ in the second.

For linear $c$ ($\varepsilon s\le c<s$), we combine the layer-comparison ideas of Kupavskii and Sokolov~\cite{KSMore} and Chi and Wang~\cite{CW0} with the recent proof of the EMC for large matchings and its stability by Chi, Sun and Wang~\cite{CSW}.
In this range, cross-layer matching constraints reduce the $m$-layer of an extremal family to the uniform Erd\H{o}s matching problem with matching parameter $\ell=s-c$.
Because sets from layers below $m$ may also appear and both the clique and cover constructions of the EMC can be extremal on the $m$-layer, the uniform extremal bound alone is not sufficient.
We use the stability results of~\cite{CSW} to show that the $m$-layer is close either to a cover family or to a clique family, and then control the lower layers separately in each case to recover $\mathcal{P}$ or $\mathcal{H}^m$.

The rest of the paper is organized as follows.
In \cref{sec:ranges}, we reduce \cref{thm:main} to the three regimes above.
In \cref{sec:completion}, we fix our notation and asymptotic conventions, collect matching and partition lemmas, and introduce the weighted setting for sublinear $c$.
In \cref{sec:left-interior}, we treat growing sublinear $c$, deferring the proof of one comparison claim to \cref{app:critical-comparison}.
In \cref{sec:bounded}, we prove the inverse-shifting lemma and treat bounded $c$.
In \cref{lin:section}, we treat the linear regime, completing the proof of \cref{thm:main}.

\section{Reduction to three ranges}
\label{sec:ranges}
We deduce \cref{thm:main} from the following three theorems.

\begin{theorem}\label{thm:bounded}
For fixed \(m\geq3\) and fixed \(c\geq0\), the following holds for all sufficiently large \(s\).
If \(c\geq2\), the unique extremal family is \(\HH^1\).
If $c=1$, then the families $\HH^0$ and $\HH^1$ have equal size and are the only extremal families.
If \(c=0\), the family \(\HH^0=\cdots=\HH^m\) is the unique extremal family.
Uniqueness is always up to relabelling.
\end{theorem}

\begin{theorem}\label{thm:sublinear}
Along every sequence with \(m\geq3\) fixed, \(c\to\infty\) and \(c=o(s)\), eventually
\[
 e(ms+c,s)=\max_{1\leq k\leq m}|\HH^k|.
\]
The extremal families are exactly the relabelled copies of the displayed families attaining this maximum.
\end{theorem}

\begin{theorem}\label{thm:linear}
For fixed \(m\geq3\) and \(\varepsilon>0\), for all sufficiently large \(s\) and all integers \(\varepsilon s\leq c<s\),
\[
 e(ms+c,s)=\max\{|\HH^m|,|\PP|\}.
\]
The extremal families are precisely the relabelled copies of the displayed families attaining this maximum.
\end{theorem}

\begin{proof}[Proof of \cref{thm:main}]
Since every candidate in \cref{thm:main} has matching number less than $s$, it suffices to show that every extremal family is a relabelled copy of one of them.
Suppose that for some fixed $m\ge3$ and arbitrarily large $s$, there is a residue $0\le c<s$ and an extremal family on $[ms+c]$ that is not isomorphic to any candidate.
Choose a sequence of such counterexamples with $s\to\infty$.
After passing to a subsequence, we may assume that $c$ is constant, that $c\to\infty$ with $c/s\to0$, or that $c/s\to\lambda$ for some $0<\lambda\le1$.
The first two cases contradict \cref{thm:bounded,thm:sublinear}, respectively.
In the last case, $c\ge(\lambda/2)s$ for all sufficiently large $s$, contrary to \cref{thm:linear}.

\end{proof}

\section{Matching and partition estimates}
\label{sec:completion}

In this section, we first introduce some notations, state three lemmas on matchings and partitions and then introduce the weighted setting for the remaining estimates.

All asymptotic statements from now on keep \(m\) fixed, with \(s\to\infty\).
Constants may depend on other explicitly fixed parameters.
For a family $\mathcal G\subseteq 2^V$, write $\mathcal G_r=\mathcal G\cap\binom Vr$ and $\mathcal G_{\le r}=\bigcup_{j=0}^r\mathcal G_j$.
Write $\binom V{\ge r}=\{E\subseteq V:|E|\ge r\}$ and interpret inadmissible binomial coefficients as zero.

For a family $\mathcal G$, let $V(\mathcal G)\coloneqq\bigcup_{E\in\mathcal G}E$ be the set of elements covered by its members.
For any set $U$, write $\mathcal G[U]\coloneqq\{E\in\mathcal G:E\subseteq U\}$.
For a family $\mathcal G$ on a nonempty ground set $V$ and an element $x\in V$, write $\deg_{\mathcal G}(x)\coloneqq|\{E\in\mathcal G:x\in E\}|$ for the \emph{degree} of $x$.
Let $\delta(\mathcal G)\coloneqq\min_{x\in V}\deg_{\mathcal G}(x)$ and $\Delta(\mathcal G)\coloneqq\max_{x\in V}\deg_{\mathcal G}(x)$ denote the \emph{minimum degree} and the \emph{maximum degree} of $\mathcal G$, respectively.

For disjoint sets $P,Q$ and integers $p,b\ge0$, write
\[
  \binom Pp\times\binom Qb\coloneqq\Bigl\{A\cup B: A\in\tbinom Pp,\ B\in\tbinom Qb\Bigr\}.
\]

\subsection{Lemmas}\label{subsec:general}

The following lemma states sufficient conditions for an $r$-uniform family to have a perfect matching after a small set of elements is deleted from its ground set.
\begin{lemma}\label{lem:dense}
  Fix an integer $r\ge2$.
  For each $N$, let $0<\rho_N\le1$, let $V$ be an $N$-set, and let $\mathcal G\subseteq\binom Vr$ satisfy
  \[
    \delta(\mathcal G)\ge\rho_NN^{r-1}
    \text{ and }
    \Bigl|\tbinom Vr\setminus\mathcal G\Bigr|=o(\rho_NN^r).
  \]
  Let $w_N=o(\rho_NN)$.
  Then there exists $N_0$ such that, for all $N\ge N_0$ and all $W\subseteq V$ with $|W|\le w_N$ and $r\mid(N-|W|)$, the family $\mathcal G[V\setminus W]$ has a perfect matching.
\end{lemma}

\begin{proof}
  Fix $\varepsilon$ with $0<\varepsilon<1/(4r(r-1)!)$.
  Fix $W\subseteq V$ with $|W|\le w_N$ and $r\mid(N-|W|)$.
  Set $V_0=V\setminus W$ and $\mathcal M=\binom Vr\setminus\mathcal G$.
  The proof has two steps.
  We first choose disjoint members of $\mathcal G[V_0]$ greedily to cover every element of $V_0$ that lies in more than $\varepsilon N^{r-1}$ members of $\mathcal M$.
  We then use a random exchange of blocks to show that the remaining elements can be partitioned into members of $\mathcal G$.

  Fix $x\in V_0$.
  Each set counted by $\deg_{\mathcal G}(x)-\deg_{\mathcal G[V_0]}(x)$ contains $\{x,y\}$ for at least one $y\in W$, so
  \[
    \deg_{\mathcal G}(x)-\deg_{\mathcal G[V_0]}(x)
    \le \sum_{y\in W}\bigl|\{E\in\tbinom Vr:\{x,y\}\subseteq E\}\bigr|
    \leq |W|\binom{N-2}{r-2}.
  \]
  Since $\delta(\mathcal G)\ge\rho_NN^{r-1}$ and $|W|\le w_N=o(\rho_NN)$, we obtain
  \begin{equation}\label{eq:dense-degree}
    \deg_{\mathcal G[V_0]}(x)
    \ge\rho_NN^{r-1}-w_N\binom{N-2}{r-2}
    =(1-o(1))\rho_NN^{r-1}.
  \end{equation}

  Let $Z=\{x\in V_0:\deg_{\mathcal M}(x)>\varepsilon N^{r-1}\}$.
  Since each member of $\mathcal M$ has size $r$, double counting yields
  \[
    \varepsilon N^{r-1}|Z|\le\sum_{x\in Z}\deg_{\mathcal M}(x)\le r|\mathcal M|=o(\rho_NN^r),
  \]
  and hence $|Z|\le r|\mathcal M|/(\varepsilon N^{r-1})=o(\rho_NN)$.

  Start with $\mathcal J_0=\emptyset$.
  If some element of $Z$ is still uncovered, then choose $x\in Z\setminus V(\mathcal J_0)$.
  Since each chosen set covers at least one new element of $Z$, we have $|\mathcal J_0|<|Z|$ and $|V(\mathcal J_0)|<r|Z|$.
  Thus, at most $r|Z|\binom{N-2}{r-2}=o(\rho_NN^{r-1})$ members of $\mathcal G[V_0]$ contain $x$ and meet $V(\mathcal J_0)$.
  By \eqref{eq:dense-degree}, for all sufficiently large $N$, some member of $\mathcal G[V_0]$ contains $x$ and avoids $V(\mathcal J_0)$.
  Add one such member to $\mathcal J_0$ and repeat whenever an element of $Z$ remains uncovered.
  Each addition preserves disjointness and decreases $|Z\setminus V(\mathcal J_0)|$ by at least one.
  Thus, the procedure stops after at most $|Z|$ additions, with $Z\subseteq V(\mathcal J_0)$ and $|\mathcal J_0|\le|Z|$.

  It remains to find a perfect matching of $\mathcal G[V']$, where $V'=V_0\setminus V(\mathcal J_0)$.
  Write $N'=|V'|$.
  Since $r\mid(N-|W|)$ and every member of $\mathcal J_0$ has size $r$, we have $N'=rt$ for some integer $t$.
  Since $|\mathcal J_0|\le|Z|$ and $\rho_N\le1$, we have $N-N'\le w_N+r|Z|=o(N)$.
  Hence, $N'=(1-o(1))N$ and $t=(1-o(1))N/r\ge r$ for all sufficiently large $N$.
  Since $Z\subseteq V(\mathcal J_0)$, every element $x\in V'$ satisfies $\deg_{\mathcal M}(x)\le\varepsilon N^{r-1}$.

  Among all partitions of $V'$ into $t$ blocks of size $r$, choose a partition $\Pi$ with the fewest missing blocks, that is, one for which $|\Pi\cap\mathcal M|$ is minimized.
  If $\Pi\cap\mathcal M=\emptyset$, then there is no missing block and we are done since $\Pi$ is already a perfect matching of $\mathcal G[V']$.

  Suppose for a contradiction that $\Pi\cap\mathcal M\ne\emptyset$, then we take $B=\{x_1,\ldots,x_r\}\in\Pi\cap\mathcal M$.
  Choose $r-1$ distinct blocks $B_1,\ldots,B_{r-1}$ from $\Pi\setminus\{B\}$ uniformly at random.
  Independently for each $1\le j\le r-1$, order the elements of $B_j$ uniformly at random as $y_{j,1},\ldots,y_{j,r}$.
  For $1\le i\le r$, set $T_i=\{x_i,y_{1,i},\ldots,y_{r-1,i}\}$.
  Then $T_1,\ldots,T_r$ partition $B\cup B_1\cup\cdots\cup B_{r-1}$ into $r$-sets.

  Fix $1\le i\le r$.
  The $(r-1)$-set $T_i\setminus\{x_i\}$ is uniformly distributed over all $(r-1)$-subsets of $V'\setminus B$ meeting $r-1$ distinct blocks of $\Pi\setminus\{B\}$.
  The number of such $(r-1)$-subsets is
  \[
    r^{r-1}\binom{t-1}{r-1}
    =(1+o(1))\frac{(N')^{r-1}}{(r-1)!}
    =(1+o(1))\frac{N^{r-1}}{(r-1)!}.
  \]
  Since $\deg_{\mathcal M}(x_i)\le\varepsilon N^{r-1}$, at most $\varepsilon N^{r-1}$ of these $(r-1)$-subsets form a missing $r$-set with $x_i$.
  Hence, $\Pr(T_i\in\mathcal M)\le(1+o(1))\varepsilon(r-1)!$.
  Since $r\varepsilon(r-1)!<1/4$, the union bound shows that for all sufficiently large $N$ the probability that at least one of $T_1,\ldots,T_r$ belongs to $\mathcal M$ is less than one.
  Thus, with positive probability all $r$ sets belong to $\mathcal G$.
  Fix such an outcome and replace $B,B_1,\ldots,B_{r-1}$ in $\Pi$ by $T_1,\ldots,T_r$.
  The resulting partition of $V'$,
  \[
    \bigl(\Pi\setminus\{B,B_1,\ldots,B_{r-1}\}\bigr)\cup\{T_1,\ldots,T_r\},
  \]
  has at most $|\Pi\cap\mathcal M|-1$ missing blocks, since the exchange removes $B\in\mathcal M$ and adds only members of $\mathcal G$.
  This contradicts the choice of $\Pi$.
  Hence, every block of $\Pi$ belongs to $\mathcal G$, and $\Pi\cup\mathcal J_0$ is a perfect matching of $\mathcal G[V_0]$.
\end{proof}

We consider partitions of $P\cup Q$ into $u$ blocks, each containing $p$ elements of $P$ and either $b$ or $b+1$ elements of $Q$.
The following variant of the mixed partition lemma of Chi and Wang~\cite[Lemma~2.6]{CW1} bounds the number of sets that must be missing when no such partition exists.

\begin{lemma}\label{lem:mixed}
  Let $p\ge0$, $b\ge2$, and $0\le h<u$ be integers.
  Let $P$ and $Q$ be disjoint sets with $|P|=pu$ and $|Q|=bu+h$.
  Let $\mathcal X$ consist of all sets $E\subseteq P\cup Q$ with $|E\cap P|=p$ and $|E\cap Q|\in\{b,b+1\}$.
  If $\mathcal G$ is a family of sets and $P\cup Q$ cannot be partitioned into $u$ members of $\mathcal G\cap\mathcal X$, then
  \[
    |\mathcal X\setminus\mathcal G|
    \ge \frac{h+1}{u}\binom{pu}{p}\binom{bu+h}{b}.
  \]
\end{lemma}

\begin{proof}
  In this proof, call a set \emph{missing} if it does not belong to $\mathcal G$.
  For $j\in\{b,b+1\}$, let $\mathcal X_j=\binom Pp\times\binom Qj$, let $I_j=|\mathcal X_j|=\binom{pu}{p}\binom{bu+h}{j}$, and let $M_j$ be the number of missing members of $\mathcal X_j$.
  Since $\mathcal X$ is the disjoint union of $\mathcal X_b$ and $\mathcal X_{b+1}$, we have $|\mathcal X\setminus\mathcal G|=M_b+M_{b+1}$.
  We cover $P\cup Q$ by $u$ random disjoint members of $\mathcal X_b$ together with $h$ leftover elements of $Q$.
  We show that, for every outcome, at least $h+1$ of the sets obtained by adding at most one leftover element to a block are missing.
  Averaging over the random choice then proves the lemma.

  Order $P$ and $Q$ independently and uniformly at random.
  Split the random ordering of $P$ into $u$ consecutive blocks $P_1,\ldots,P_u$ of size $p$, taking every $P_i=\emptyset$ if $p=0$.
  Split the first $bu$ elements in the random ordering of $Q$ into $u$ consecutive blocks $Q_1,\ldots,Q_u$ of size $b$, and denote the remaining $h$ elements by $y_1,\ldots,y_h$.
  Set $B_i=P_i\cup Q_i$ for $1\le i\le u$.
  Thus, $B_1,\ldots,B_u$ are pairwise disjoint members of $\mathcal X_b$, and they cover every element of $P\cup Q$ except $y_1,\ldots,y_h$.
  Moreover, every set $B_i\cup\{y_t\}$ with $1\le i\le u$ and $1\le t\le h$ belongs to $\mathcal X_{b+1}$.

  Let $z_b$ be the number of missing blocks among $B_1,\ldots,B_u$.
  Let $z_{b+1}$ be the number of missing extensions $B_i\cup\{y_t\}$ with $1\le i\le u$ and $1\le t\le h$.
  We first show that every ordering satisfies
  \begin{equation}\label{eq:mixed-pointwise}
    z_b+z_{b+1}\ge h+1.
  \end{equation}
  If $h=0$, then $B_1,\ldots,B_u$ partition $P\cup Q$.
  By hypothesis, at least one $B_i$ is missing, and hence $z_b\ge1$.
  Each $B_i$ is a uniformly random member of $\mathcal X_b$, so $\mathbb E z_b=uM_b/I_b$.
  Taking expectations, we obtain
  \[
    |\mathcal X\setminus\mathcal G|
    \ge M_b
    =\frac{I_b}{u}\mathbb E z_b
    \ge\frac{I_b}{u}.
  \]
  This proves the lemma when $h=0$.

  Assume henceforth that $h\ge1$, so $I_{b+1}>0$.
  Suppose for a contradiction that $z_b+z_{b+1}\le h$.
  Then at most $h$ blocks are missing.
  Since $u\ge h+1$, after relabelling the blocks we may assume that every missing block lies among $B_1,\ldots,B_{h+1}$.
  The blocks $B_{h+2},\ldots,B_u$ therefore belong to $\mathcal G$, and we keep them unchanged.
  We distribute $y_1,\ldots,y_h$ among $B_1,\ldots,B_{h+1}$ in $h+1$ cyclic ways.
  For $1\le i,j\le h+1$, let $\pi_j(i)$ be the unique element of $\{1,\ldots,h+1\}$ congruent to $i+j-1$ modulo $h+1$.
  Set
  \[
    B_i^{(j)}=
    \begin{cases}
      B_i\cup\{y_{\pi_j(i)}\} & \text{if } \pi_j(i)\le h, \\
      B_i                     & \text{if } \pi_j(i)=h+1.
    \end{cases}
  \]
  For fixed $j$, the map $\pi_j$ is a permutation of $\{1,\ldots,h+1\}$.
  Thus, each $y_t$ is added to exactly one block, and exactly one block receives no new element.
  Hence, for every $1\le j\le h+1$, the sets
  \[
    B_1^{(j)},\ldots,B_{h+1}^{(j)},B_{h+2},\ldots,B_u
  \]
  form a partition of $P\cup Q$ into $u$ members of $\mathcal X$.
  By hypothesis, each of these $h+1$ partitions contains a missing set, which must be one of $B_1^{(j)},\ldots,B_{h+1}^{(j)}$.
  On the other hand, for fixed $i$, the map $j\mapsto\pi_j(i)$ is also a permutation of $\{1,\ldots,h+1\}$.
  Thus, a missing block $B_i$ with $i\le h+1$ equals $B_i^{(j)}$ for exactly one $j$, namely the one with $\pi_j(i)=h+1$.
  Similarly, a missing set $B_i\cup\{y_t\}$ equals $B_i^{(j)}$ for exactly one $j$ if $i\le h+1$, and for no $j$ if $i\ge h+2$.
  Therefore, at most $z_b+z_{b+1}\le h$ of the $h+1$ partitions contain a missing set, a contradiction.
  This proves \eqref{eq:mixed-pointwise}.

  We now take expectations in \eqref{eq:mixed-pointwise}.
  Since the orderings of $P$ and $Q$ are uniform and independent, each $B_i$ is a uniformly random member of $\mathcal X_b$.
  Similarly, each $Q_i\cup\{y_t\}$ is a uniformly random $(b+1)$-subset of $Q$, so each $B_i\cup\{y_t\}$ is a uniformly random member of $\mathcal X_{b+1}$.
  Hence, each $B_i$ is missing with probability $M_b/I_b$, and each $B_i\cup\{y_t\}$ is missing with probability $M_{b+1}/I_{b+1}$.
  There are $u$ blocks and $uh$ pairs $(i,t)$, so by linearity of expectation we have
  \[
    \mathbb E z_b=\frac{uM_b}{I_b}
    \text{ and }
    \mathbb E z_{b+1}=\frac{uhM_{b+1}}{I_{b+1}}.
  \]
  Next, we compare $I_{b+1}$ with $I_b$.
  Since $u\ge h+1$, we have
  \[
    \frac{I_{b+1}}{I_b}
    =\frac{bu+h-b}{b+1}
    =h+\frac{b(u-1-h)}{b+1}
    \ge h.
  \]
  Taking expectations in \eqref{eq:mixed-pointwise} and using $|\mathcal X\setminus\mathcal G|=M_b+M_{b+1}$, we obtain
  \[
    h+1
    \le\frac{uM_b}{I_b}+\frac{uhM_{b+1}}{I_{b+1}}
    \le\frac{u}{I_b}(M_b+M_{b+1})
    =\frac{u}{I_b}|\mathcal X\setminus\mathcal G|.
  \]
  Multiplying by $I_b/u$ and using $I_b=\binom{pu}{p}\binom{bu+h}{b}$ proves the lemma.
\end{proof}

The following lemma bounds the density of a subfamily of a product family in terms of its matching number.

\begin{lemma}\label{lem:blocks}
  Let $P$ and $Q$ be disjoint finite sets, and let $p\ge0$ and $q\ge1$ be integers.
  Set $r=\lfloor|Q|/q\rfloor$, and assume that $r\ge1$ and $pr\le|P|$.
  Set $\mathcal X=\binom Pp\times\binom Qq$.
  Then every subfamily $\mathcal G\subseteq\mathcal X$ satisfies
  \[
    \frac{|\mathcal G|}{|\mathcal X|}\le\frac{\nu(\mathcal G)}r.
  \]
\end{lemma}

\begin{proof}
  Since $pr\le|P|$, $qr\le|Q|$, and $q\ge1$, the family $\mathcal X$ contains a matching of size $r$.
  Choose a matching $\mathcal M\subseteq\mathcal X$ of size $r$ uniformly at random.
  Permutations within $P$ and within $Q$ preserve the distribution of $\mathcal M$ and can send any member of $\mathcal X$ to any other.
  Since $|\mathcal M|=r$, every member of $\mathcal X$ belongs to $\mathcal M$ with probability $r/|\mathcal X|$.
  Hence, $\mathbb E|\mathcal M\cap\mathcal G|=r|\mathcal G|/|\mathcal X|$.
  Since $\mathcal M\cap\mathcal G$ is a matching in $\mathcal G$, its expected size is at most $\nu(\mathcal G)$, which proves the inequality.
\end{proof}

\subsection{The weighted setting}\label{subsec:unused}

Throughout the rest of this section, assume that $c\to\infty$ and $c=o(s)$.
Let $\mathcal F\subseteq2^{[n]}$ satisfy $\nu(\mathcal F)<s$.
We call a subset of $[n]$ \emph{present} if it belongs to $\mathcal F$ and \emph{missing} otherwise.
Fix an integer $1\le k\le m$ and recall that $a_k=ms-kc-1$.
Choose $S\subseteq[n]$ with $|S|=a_k-d$, where $d=O(c)$ may be positive, zero, or negative, and set $T=[n]\setminus S$.

Assign weight $k+1$ to each element of $S$ and weight $k$ to each element of $T$.
The weight of a set $E\subseteq[n]$ is $w(E)\coloneqq k|E|+|E\cap S|$.
Since $n=ms+c$ and $|S|=ms-kc-1-d$, the total weight of $[n]$ is $w([n])=kn+|S|=m(k+1)s-1-d$.
For any center $B\subseteq[n]$, define
\begin{equation}\label{eq:auxiliary-family}
  \mathcal K_k(B)\coloneqq\{E\subseteq[n]:k|E|+|E\cap B|\ge m(k+1)\}.
\end{equation}
Note that $\mathcal K_k(S)=\mathcal H^k(S)$ when $d=0$ by \eqref{eq:models-H}.
For general $d$, we have $E\in\mathcal K_k(S)$ if and only if $w(E)\ge m(k+1)$.
If $E\in\mathcal K_k(S)$, then $(k+1)|E|\ge w(E)\ge m(k+1)$, and hence $|E|\ge m$.
If $E\notin\mathcal K_k(S)$, then $k|E|\le w(E)\le m(k+1)-1<2km$, and hence $|E|<2m$.
For any set $E\subseteq[n]$, write $|E|=m+h$.
Substituting $|E\cap S|=m+h-|E\cap T|$ into $w(E)=k|E|+|E\cap S|$, we obtain
\begin{equation}\label{eq:type-split}
  w(E)=m(k+1)+(k+1)h-|E\cap T|.
\end{equation}
Thus, $E\notin\mathcal K_k(S)$ if and only if $|E\cap T|\ge(k+1)h+1$.

Let $\mathcal J\subseteq\mathcal F\setminus\mathcal K_k(S)$ be a matching, and set $q=|\mathcal J|$.
Write $\xi(\mathcal J)\coloneqq\sum_{E\in\mathcal J}(|E|-m)$.
Define the total weight deficit of $\mathcal J$ by
\begin{equation}\label{eq:matching-deficit}
  D_k(\mathcal J)\coloneqq\sum_{E\in\mathcal J}\bigl(m(k+1)-w(E)\bigr).
\end{equation}
Every $E\in\mathcal J$ satisfies $1\le m(k+1)-w(E)\le m(k+1)$ and $|E|<2m$, so $||E|-m|\le m$.
Summing over $E\in\mathcal J$ yields
\begin{equation}\label{eq:matching-parameters}
  q\le D_k(\mathcal J) \text{ and } |\xi(\mathcal J)|\le mq.
\end{equation}
Let $\overline V=[n]\setminus V(\mathcal J)$ be the set of elements uncovered by $\mathcal J$.
Since the members of $\mathcal J$ are pairwise disjoint, we have $|V(\mathcal J)|=mq+\xi(\mathcal J)$ and $w(V(\mathcal J))=m(k+1)q-D_k(\mathcal J)$.
Set $C=c-\xi(\mathcal J)$ and $z=D_k(\mathcal J)-d-1$.
Both $C$ and $z$ may be negative.
Subtracting $|V(\mathcal J)|$ from $n=ms+c$ and $w(V(\mathcal J))$ from $w([n])=m(k+1)s-1-d$, we obtain
\[
  |\overline V|=m(s-q)+C
  \text{ and }
  w(\overline V)=m(k+1)(s-q)+z.
\]
Since $\overline V\cap S=S\setminus V(\mathcal J)$ and $w(\overline V)=k|\overline V|+|\overline V\cap S|$, we have $|S\setminus V(\mathcal J)|=w(\overline V)-k|\overline V|$.
Using $|T\setminus V(\mathcal J)|=|\overline V|-|S\setminus V(\mathcal J)|$, we obtain
\begin{equation}\label{eq:balance}
  |S\setminus V(\mathcal J)|  =m(s-q)-kC+z
  \text{ and }
  |T\setminus V(\mathcal J)|  =(k+1)C-z.
\end{equation}

Define
\begin{equation}\label{eq:deficit-max}
  D_k\coloneqq\max\bigl\{D_k(\mathcal J):
  \mathcal J\subseteq\mathcal F\setminus\mathcal K_k(S)
  \text{ is a matching}\bigr\}.
\end{equation}
The empty matching is included, so $D_k\ge0$.

\subsection{An upper bound on the matching deficit}

\begin{lemma}\label{lem:completion}
  Assume that the following two conditions hold.
  \begin{enumerate}
    \item[\textup{(i)}] For every fixed $K>0$ and all sufficiently large $s$, every $S'\subseteq S$ with $|S\setminus S'|\le Kc$ and $m\mid|S'|$ can be partitioned into members of $\mathcal F_m$.
    \item[\textup{(ii)}] We have
      \[
        \left|\left(\binom S{m-k}\times\binom T{k+1}\right)\setminus\mathcal F\right|
        =o\!\left(s^{m-k}c^{k+1}\right).
      \]
  \end{enumerate}
  Then $D_k\le d+o(c)$.
\end{lemma}

\begin{proof}
  Suppose for a contradiction that $D_k\ge d+\varepsilon c$ for some constant $\varepsilon>0$ and infinitely many $s$.
  Restrict to these values of $s$.
  We construct an $s$-matching in $\mathcal F$ in three steps, contradicting $\nu(\mathcal F)<s$.
  First, choose an inclusion-minimal matching $\mathcal J\subseteq\mathcal F\setminus\mathcal K_k(S)$ (possibly empty) satisfying $D_k(\mathcal J)\ge d+\varepsilon c$.
  Second, when $|S\setminus V(\mathcal J)|<m(s-|\mathcal J|)$, greedily add disjoint members of $\bigl(\binom S{m-k}\times\binom T{k+1}\bigr)\cap\mathcal F$ avoiding $V(\mathcal J)$ by~\textup{(ii)}.
  Third, partition a suitable subset of the remaining elements of $S$ into members of $\mathcal F_m$ by~\textup{(i)} to complete the $s$-matching.

  If $\mathcal J=\emptyset$, then $D_k(\mathcal J)=0$.
  If $\mathcal J\ne\emptyset$, fix $E\in\mathcal J$.
  By minimality of $\mathcal J$, we have $D_k(\mathcal J\setminus\{E\})<d+\varepsilon c$.
  Since $m(k+1)-w(E)\le m(k+1)$, we obtain $D_k(\mathcal J)=D_k(\mathcal J\setminus\{E\})+m(k+1)-w(E)<d+\varepsilon c+m(k+1)$.
  In both cases, since $d=O(c)$, we have $D_k(\mathcal J)=O(c)$ and $z=D_k(\mathcal J)-d-1\ge\varepsilon c-1$.
  By \eqref{eq:matching-parameters}, we have $q=O(c)$ and $|\xi(\mathcal J)|=O(c)$, so $C=c-\xi(\mathcal J)=O(c)$.
  Since $|T\setminus V(\mathcal J)|\ge0$, \eqref{eq:balance} implies $(k+1)C\ge z\ge\varepsilon c-1$, and hence $C>0$ for all sufficiently large $s$.
  We split the extension into two cases according to whether $z\ge kC$ or $z<kC$.

  First suppose that $z\ge kC$.
  By \eqref{eq:balance}, we have $|S\setminus V(\mathcal J)|=m(s-q)+(z-kC)\ge m(s-q)$.
  Since $q=O(c)=o(s)$, we have $s-q>0$ for all sufficiently large $s$.
  Choose a subset $S'\subseteq S\setminus V(\mathcal J)$ of size $m(s-q)$.
  Since $|S|=ms-kc-1-d$, we have $|S\setminus S'|=|S|-|S'|=mq-kc-1-d=O(c)$.
  By hypothesis~\textup{(i)}, $\mathcal F_m[S']$ has a perfect matching $\mathcal M'$ of size $s-q$.
  Since $S'\cap V(\mathcal J)=\emptyset$, the union $\mathcal J\cup\mathcal M'$ is a matching of size $s$ in $\mathcal F$, a contradiction.

  Suppose now that $z<kC$.
  In this case, $|S\setminus V(\mathcal J)|<m(s-q)$, so $m$-sets in $S$ alone cannot extend $\mathcal J$ to size $s$.
  We first extend $\mathcal J$ by members of $\bigl(\binom{S}{m-k}\times\binom{T}{k+1}\bigr)\cap\mathcal F$.
  Each such set uses $k$ fewer elements of $S$ than an $m$-set contained in $S$, allowing us to complete the matching with $m$-sets in $S$.
  Set
  \[
    u=\left\lfloor\frac12\left(\frac{z}{k+1}+\frac{z}{k}\right)\right\rfloor
    \text{ and }
    v=C-u.
  \]
  Since $z\ge\varepsilon c-1$ and $c\to\infty$, the midpoint of $(z/(k+1),z/k)$ has distance $z/(2k(k+1))=\Omega(c)$ from both endpoints.
  Thus, there exists a constant $\eta>0$ depending only on $k$ and $\varepsilon$ such that, for all sufficiently large $s$,
  \begin{equation}\label{eq:completion-margins}
    (k+1)u-z\ge\eta c \text{ and } z-ku\ge\eta c.
  \end{equation}
  In particular, $0<u<z/k<C$, so $1\le v<C=O(c)$.

  We choose pairwise disjoint sets $E_1,\ldots,E_v\in\bigl(\binom S{m-k}\times\binom T{k+1}\bigr)\cap\mathcal F$ avoiding $V(\mathcal J)$ one by one.
  Suppose that $E_1,\ldots,E_j$ have been chosen for some $0\le j<v$, and set $U_j=V(\mathcal J)\cup\bigcup_{i=1}^j E_i$.
  Let $S_j=S\setminus U_j$ and $T_j=T\setminus U_j$.
  Each set $E_i$ uses $m-k$ elements of $S$ and $k+1$ elements of $T$.
  Since $C-j\ge C-v=u$ and $q+v=O(c)=o(s)$, we obtain from \eqref{eq:balance} and \eqref{eq:completion-margins}
  \[
    \begin{aligned}
      |T_j| & =(k+1)(C-j)-z\ge\eta c, \\
      |S_j| & =m(s-q)-kC+z-(m-k)j
      \ge m(s-q-v)+(z-ku)\ge\frac{ms}{2}
    \end{aligned}
  \]
  for all sufficiently large $s$.
  Hence, $\binom{S_j}{m-k}\times\binom{T_j}{k+1}$ contains $\binom{|S_j|}{m-k}\binom{|T_j|}{k+1}=\Omega(s^{m-k}c^{k+1})$ sets.
  By hypothesis~\textup{(ii)}, for all sufficiently large $s$, at least one set in $\binom{S_j}{m-k}\times\binom{T_j}{k+1}$ belongs to $\mathcal F$.
  Choose such a set as $E_{j+1}$.

  After $E_1,\ldots,E_v$ are chosen, let $S_v=S\setminus\bigl(V(\mathcal J)\cup\bigcup_{i=1}^v E_i\bigr)$.
  By \eqref{eq:balance} and $C-v=u$, we have $|S_v|=m(s-q)-kC+z-(m-k)v=m(s-q-v)+(z-ku)$.
  Since $z-ku\ge\eta c>0$ and $q+v=o(s)$, we have $0<m(s-q-v)<|S_v|$ for all sufficiently large $s$.
  Choose a subset $S'\subseteq S_v$ of size $m(s-q-v)$.
  Then $|S\setminus S'|=|S|-|S'|=m(q+v)-kc-1-d=O(c)$.
  By hypothesis~\textup{(i)}, $\mathcal F_m[S']$ has a perfect matching $\mathcal M'$ of size $s-q-v$.
  Since $S'\subseteq S_v$, the union $\mathcal J\cup\{E_1,\ldots,E_v\}\cup\mathcal M'$ is a matching of size $s$ in $\mathcal F$, a contradiction.
\end{proof}

\subsection{Missing sets in the auxiliary family}

We now prove a lower bound on the number of members of $\mathcal K_k(S)$ missing from $\mathcal F$.
We write $x_+=\max\{x,0\}$.

\begin{lemma}\label{lem:missing}
  Suppose that the partition condition~\textup{(i)} of \cref{lem:completion} holds and that $d=o(c)$ and $D_k=o(c)$.
  Then, for some constant $\gamma=\gamma(m,k)>0$ and all sufficiently large $s$,
  \[
    |\mathcal K_k(S)\setminus\mathcal F|
    \ge \gamma(D_k-d)_+s^{m-k}c^k.
  \]
\end{lemma}

\begin{proof}
  If $D_k\le d$, the right-hand side is zero.
  Assume now that $D_k>d$, and choose a matching $\mathcal J\subseteq\mathcal F\setminus\mathcal K_k(S)$ with $D_k(\mathcal J)=D_k$.
  Let $q,\xi(\mathcal J),C,z$ be the parameters of $\mathcal J$ from \cref{subsec:unused}, and set $S_0=S\setminus V(\mathcal J)$ and $T_0=T\setminus V(\mathcal J)$.
  We proceed in two steps.
  First, for each subset $R\subseteq S_0$ of a suitable size, we apply \cref{lem:mixed} on $R\cup T_0$ to find $\Omega((D_k-d)c^m)$ members of $\mathcal K_k(S)\setminus\mathcal F$.
  Second, we average over a uniformly random choice of $R$.

  Set $p=m-k$ and $b=k+1$.
  Since $D_k$ and $d$ are integers with $D_k>d$, we have $z=D_k-d-1\ge0$.
  By \eqref{eq:matching-parameters}, we have $q\le D_k=o(c)$ and $|\xi(\mathcal J)|\le mq=o(c)$.
  Write $z=kh+e$ with integers $h=\lfloor z/k\rfloor\ge0$ and $0\le e<k$.
  Since $z=o(c)$, we have $h=o(c)$.
  Moreover, since $z+1=D_k-d$, we have $h+1=\lceil(D_k-d)/k\rceil\ge(D_k-d)/k$.
  Set $u=C-h=c-\xi(\mathcal J)-h$ and $v=s-q-u$.
  Since $|\xi(\mathcal J)|+h=o(c)$ and $q+u=O(c)=o(s)$, we have $u\sim c$ and $v\sim s$.
  In particular, for all sufficiently large $s$, we have $0\le h<u$ and $v\ge1$.
  Substituting $C=u+h$ and $z=kh+e$ into \eqref{eq:balance}, we obtain
  \[
    |S_0|=mv+pu+e \text{ and } |T_0|=bu+h-e.
  \]

  Fix any $(pu+e)$-subset $R\subseteq S_0$.
  Let $P_R$ consist of the $pu$ smallest elements of $R$ (with $P_R=\emptyset$ when $p=0$), and set $Q_R=T_0\cup(R\setminus P_R)$.
  Then $P_R$ and $Q_R$ are disjoint sets with $|P_R|=pu$ and $|Q_R|=bu+h$.
  The remaining set $S_0\setminus R$ has size $mv$.
  Since $S_0\setminus R\subseteq S$, we have $|S\setminus(S_0\setminus R)|=|S|-mv=m(q+u)-kc-1-d=O(c)$, which does not depend on $R$.
  By hypothesis~\textup{(i)} of \cref{lem:completion}, $\mathcal F_m[S_0\setminus R]$ has a perfect matching $\mathcal J_R$ of size $v$.

  The set $P_R\cup Q_R=R\cup T_0$ is disjoint from both $V(\mathcal J)$ and $V(\mathcal J_R)=S_0\setminus R$.
  A partition of $P_R\cup Q_R$ into $u$ members of $\mathcal F$ would therefore extend $\mathcal J\cup\mathcal J_R$ to a matching of size $q+v+u=s$, contradicting $\nu(\mathcal F)<s$.
  Define
  \[
    \mathcal M_R=\left\{E\subseteq P_R\cup Q_R:
    |E\cap P_R|=p,\ |E\cap Q_R|\in\{b,b+1\}\right\}\setminus\mathcal F,
  \]
  and set $N_R=|\mathcal M_R|$.
  The families $\binom{P_R}{p}\times\binom{Q_R}{b}$ and $\binom{P_R}{p}\times\binom{Q_R}{b+1}$ are disjoint because their members have sizes $p+b=m+1$ and $p+b+1=m+2$, respectively.
  We have $\binom{pu}{p}=\Theta(u^p)$, and $0\le h<u$ implies $\binom{bu+h}{b}=\Theta(u^b)$.
  Applying \cref{lem:mixed} with $\mathcal G=\mathcal F$, $P=P_R$, and $Q=Q_R$, we obtain
  \begin{equation}\label{eq:missing-per-R}
    N_R\ge\frac{h+1}{u}\binom{pu}{p}\binom{bu+h}{b}
    =\Omega\!\left((D_k-d)c^m\right)
  \end{equation}
  uniformly over all $R\in\binom{S_0}{pu+e}$, since $u\sim c$, $p+b-1=m$, and $h+1\ge(D_k-d)/k$.
  Every set $E\in\mathcal M_R$ has size at least $m+1$ and satisfies $|E\cap S|\ge|E\cap P_R|=p=m-k$.
  Hence, $w(E)\ge k(m+1)+p=m(k+1)$, so $\mathcal M_R\subseteq\mathcal K_k(S)\setminus\mathcal F$.

  Now choose $R$ uniformly at random from $\binom{S_0}{pu+e}$.
  We show that every $E\in\mathcal K_k(S)\setminus\mathcal F$ satisfies
  \begin{equation}\label{eq:missing-probability}
    \Pr(E\in\mathcal M_R)=O\bigl((c/s)^p\bigr)
  \end{equation}
  uniformly in $E$.
  Indeed, if $|E|\notin\{m+1,m+2\}$, then $E\notin\mathcal M_R$ and $\Pr(E\in\mathcal M_R)=0$.
  Suppose now that $|E|\in\{m+1,m+2\}$.
  Whenever $E\in\mathcal M_R$, the intersection $E\cap P_R$ is a $p$-subset of $E\cap S_0$ contained in $R$.
  The set $E\cap S_0$ has at most $\binom{m+2}p$ subsets of size $p$.
  Each fixed $p$-subset of $S_0$ lies in $R$ with probability $\binom{pu+e}p/\binom{|S_0|}p$, which equals $1$ when $p=0$.
  Since $u\sim c$ and $|S_0|\sim ms$, \eqref{eq:missing-probability} follows from the union bound.

  Since $\mathcal M_R\subseteq\mathcal K_k(S)\setminus\mathcal F$, we have $\mathbb E N_R=\sum_{E\in\mathcal K_k(S)\setminus\mathcal F}\Pr(E\in\mathcal M_R)$ by linearity of expectation.
  Combining \eqref{eq:missing-per-R} and \eqref{eq:missing-probability}, we obtain
  \[
    \Omega\bigl((D_k-d)c^m\bigr)
    \le\mathbb E N_R
    \le|\mathcal K_k(S)\setminus\mathcal F|\cdot O\bigl((c/s)^p\bigr),
  \]
  where the implicit constants depend only on $m$ and $k$.
  Substituting $p=m-k$ proves the claimed lower bound.
\end{proof}

\subsection{Present sets outside the auxiliary family}

We now turn from $\mathcal K_k(S)\setminus\mathcal F$ to $\mathcal F\setminus\mathcal K_k(S)$, whose members are the sets $E\in\mathcal F$ with
\[
  k|E|+|E\cap S|<m(k+1).
\]

\begin{lemma}\label{lem:cover}
  Every subfamily $\mathcal G\subseteq\mathcal F\setminus\mathcal K_k(S)$ satisfies
  \[
    |\mathcal G|\le D_k\bigl((2m-1)\Delta(\mathcal G)+1\bigr),
  \]
  where $D_k$ is the maximum of $\sum_{E\in\mathcal J}\bigl(m(k+1)-k|E|-|E\cap S|\bigr)$ over all matchings $\mathcal J\subseteq\mathcal F\setminus\mathcal K_k(S)$, including the empty matching.
\end{lemma}

\begin{proof}
  Choose a maximal matching $\mathcal J$ in $\mathcal F\setminus\mathcal K_k(S)$.
  Each member of $\mathcal J$ contributes at least one to $D_k(\mathcal J)$, so $|\mathcal J|\le D_k(\mathcal J)\le D_k$.
  Every member of $\mathcal F\setminus\mathcal K_k(S)$ has size at most $2m-1$, so $|V(\mathcal J)|\le(2m-1)D_k$.
  Every member of $\mathcal G\setminus\mathcal J$ meets $V(\mathcal J)$, since otherwise it could be added to $\mathcal J$.
  Summing degrees over $V(\mathcal J)$, we obtain
  \[
    |\mathcal G\setminus\mathcal J|
    \le |V(\mathcal J)|\Delta(\mathcal G)
    \le (2m-1)D_k\Delta(\mathcal G).
  \]
  Since $|\mathcal G\cap\mathcal J|\le|\mathcal J|\le D_k$, it follows that
  \[
    |\mathcal G|
    \le (2m-1)D_k\Delta(\mathcal G)+D_k
    = D_k\bigl((2m-1)\Delta(\mathcal G)+1\bigr).\qedhere
  \]
\end{proof}

\section{Extremal families in the sublinear range}
\label{sec:left-interior}
To prove \cref{thm:sublinear}, we first use the growth rate of $c$ relative to $s$ to choose an index $k$ and compare an extremal family $\mathcal F$ with $\mathcal H^k$.
We choose an $a_k$-set $A$ maximizing $|\mathcal F_m[A]|$ and let $U$ be the set of vertices of low degree in $\mathcal F_m[A]$.
We show that, after passing to a subsequence, the number $d=|U|$ satisfies one of three alternatives.
If $d=0$, then $\mathcal F=\mathcal H^k(A)$, whereas $0<d=o(c)$ contradicts extremality.
In the remaining case, $d=c+o(c)$ and $k<m$, so $A\setminus U$ has size $a_{k+1}+o(c)$ because $a_{k+1}=a_k-c$.
We then show that $d=c$ and $\mathcal F=\mathcal H^{k+1}(A\setminus U)$.

\subsection{Choosing the candidate families}\label{subsec:index-center}

Suppose for a contradiction that \cref{thm:sublinear} fails.
Since $\nu(\mathcal H^j)<s$ for $1\le j\le m$, the conclusion holds for a pair $(s,c)$ whenever every extremal family is a relabelling of some $\mathcal H^j$ with $1\le j\le m$.
Indeed, every extremal family then attains $\max_{1\le j\le m}|\mathcal H^j|$, and every relabelling of a candidate attaining this maximum is extremal.
Hence, there are pairs $(s_i,c_i)$ with $s_i\to\infty$, $c_i\to\infty$ and $c_i=o(s_i)$, together with extremal families $\mathcal F_i\subseteq2^{[ms_i+c_i]}$ with $\nu(\mathcal F_i)<s_i$, such that no $\mathcal F_i$ is a relabelling of $\mathcal H^j(m,s_i,s_i-c_i)$ for any $1\le j\le m$.
We obtain a contradiction by showing that, along a subsequence, every $\mathcal F_i$ is a relabelling of one of these families.

For $0\leq j\leq m$ and $i\geq1$, set $t_{j,i}=c_i^{j+1}/s_i^j$.
Then $t_{0,i}\to\infty$ and $t_{j,i}/t_{j-1,i}=c_i/s_i\to0$ for $j\geq1$.
Let $k$ be the least index $1\leq j<m$ for which $t_{j,i}$ does not tend to infinity as $i\to\infty$.
If no such index exists, then set $k=m$.
In either case, the choice of $k$ and $t_{0,i}\to\infty$ imply $t_{k-1,i}\to\infty$.
If $k<m$, then $t_{k,i}$ has a bounded subsequence, so we can choose increasing indices $i_r$ such that $t_{k,i_r}\to\tau\in[0,\infty)$.
If $k=m$, then set $i_r=r$.
We henceforth work along this subsequence with $k$ fixed and write $s=s_{i_r}$, $c=c_{i_r}$, $\mathcal F=\mathcal F_{i_r}$, and $t_j=t_{j,i_r}$.
We compare $\mathcal F$ with $\mathcal H^k$.
Recall from \eqref{eq:models-H} that the center of $\mathcal{H}^k(A_k)$ has size $a_k=ms-kc-1$.
Among all $a_k$-subsets of $[n]$, we choose one, say $A$, such that $|\mathcal{F}_m[A]|$ is maximized.
Set $\rho=\sqrt{c/s}$ and let $U=\{x\in A:\deg_{\mathcal F_m[A]}(x)\leq\rho s^{m-1}\}$.

We first show that $|U|=O(c)$ by bounding $\bigl|\binom{[n]}{\geq m}\setminus\mathcal F\bigr|$.
Since $\nu(\mathcal H^m)<s$, we have $|\mathcal F|\geq|\mathcal H^m|$.
By \eqref{eq:models-H}, the family $\mathcal H^m$ consists of every set of size at least $m+1$ and all $m$-subsets of $[a_m]$.
Every set in $\binom{[n]}{\ge m}\setminus\mathcal H^m$ is therefore an $m$-set containing at least one of the $n-a_m=(m+1)c+1$ elements outside $[a_m]$.
Since $|\mathcal F|\ge|\mathcal H^m|$ and $\mathcal H^m\subseteq\binom{[n]}{\ge m}$, we obtain
\begin{equation}\label{eq:left-global-missing}
  \begin{aligned}
    \left|\binom{[n]}{\ge m}\setminus\mathcal F\right|
    &\le \left|\binom{[n]}{\ge m}\setminus\mathcal H^m\right|+\sum_{j=0}^{m-1}|\mathcal F_j|\\
    &\le ((m+1)c+1)\binom{n-1}{m-1}+\sum_{j=0}^{m-1}\binom nj=O(cs^{m-1}).
  \end{aligned}
\end{equation}

Since $a_k\sim ms$ and $\rho=o(1)$, each element of $U$ lies in $\Omega(s^{m-1})$ missing $m$-subsets of $A$.
Each missing set is counted at most $m$ times, so we obtain from \eqref{eq:left-global-missing}
\[
  |U|s^{m-1}
  =O\!\left(\left|\tbinom Am\setminus\mathcal F\right|\right)
  =O(cs^{m-1}).
\]
Hence, $|U|=O(c)$.

Set $S=A\setminus U$.
Since $|A|=a_k$, we have $|S|=a_k-d$, where $d=|U|=O(c)$.
Write $T=[n]\setminus S$, so $|T|=(k+1)c+1+d=O(c)$.
We use \eqref{eq:auxiliary-family} with center $S$.

For a matching $\mathcal J\subseteq\mathcal F\setminus\mathcal K_k(S)$, let $D_k(\mathcal J)$ denote its total weight deficit as in \eqref{eq:matching-deficit}, and let $D_k$ be the maximum in \eqref{eq:deficit-max}.

For integers $p,q\ge0$, let $\mathcal X(p,q)=\binom Sp\times\binom Tq$ be the family of sets with $p$ elements in $S$ and $q$ in $T$.
If $p+q=m+h$ with $h\ge0$, then by \eqref{eq:type-split} a set of type $(p,q)$ lies outside $\mathcal K_k(S)$ exactly when $q\ge q_h$, where $q_h=(k+1)h+1$.
Since $q\le m+h$, this can occur only for $0\le h\le L_k=\lfloor(m-1)/k\rfloor$.
For $1\le h\le L_k$, write $p_h=m+h-q_h=m-kh-1$ and $\mathcal X_h=\mathcal X(p_h,q_h)$ for the type with exactly $q_h$ elements in $T$ on layer $m+h$.
Let $\mathcal G_h=\mathcal F\cap\mathcal X_h$ be its present members and let $\ell_h=\lfloor|T|/q_h\rfloor$ be the maximum number of pairwise disjoint $q_h$-subsets of $T$.

Fix $0\le h\le L_k$ and $q_h\le q\le m+h$, and let $p=m+h-q$.
Since $|S|=O(s)$, $|T|=O(c)$, and $c<s$, counting all sets of type $(p,q)$ and those containing a fixed element gives
\[
  |\mathcal X(p,q)|=O(s^pc^q)
  \text{ and }
  \Delta(\mathcal X(p,q))
  =O(s^{p-1}c^q+s^pc^{q-1})
  =O(s^pc^{q-1}).
\]
Substituting $s^pc^{q-1}=s^{m-1}t_k^h(c/s)^{q-q_h}$, we obtain
\begin{equation}\label{eq:left-type-estimates}
  |\mathcal X(p,q)|
  =O\!\left(cs^{m-1}t_k^h(c/s)^{q-q_h}\right)
  \text{ and }
  \Delta(\mathcal X(p,q))
  =O\!\left(s^{m-1}t_k^h(c/s)^{q-q_h}\right).
\end{equation}

\begin{claim}\label{clm:outside-family}
  We have $\Delta(\mathcal F\setminus\mathcal K_k(S))=O(s^{m-1})$ and $|\mathcal F\setminus\mathcal K_k(S)|=O(D_ks^{m-1})$.
\end{claim}

\begin{proof}
  If $k<m$, then $t_k=O(1)$ on the chosen subsequence.
  If $k=m$, then $L_m=0$, so only $h=0$ occurs.
  Since $(c/s)^{q-q_h}\le 1$ for $q\ge q_h$, summing \eqref{eq:left-type-estimates} over the finitely many allowed types and using $\Delta(\mathcal F_{\le m-1})=O(s^{m-2})$ yields $\Delta(\mathcal F\setminus\mathcal K_k(S))=O(s^{m-1})$.
  Applying \cref{lem:cover}, we obtain $|\mathcal F\setminus\mathcal K_k(S)|=O(D_ks^{m-1})$.
\end{proof}

To use \cref{clm:outside-family}, we next bound $D_k$ in terms of $d$.
We first verify hypothesis~\textup{(i)} of \cref{lem:completion}, which is also required in \cref{lem:missing}.

\begin{claim}\label{clm:linear-completion}
  For every fixed $K>0$ and all sufficiently large $s$, $\mathcal F_m[S']$ has a perfect matching whenever $S'\subseteq S$, $|S\setminus S'|\leq Kc$, and $m\mid|S'|$.
\end{claim}

\begin{proof}
  Fix $K>0$.
  Since $\rho=\sqrt{c/s}\to0$, we have $c=o(\rho s)$.
  For each $x\in S=A\setminus U$, we have $\deg_{\mathcal F_m[A]}(x)>\rho s^{m-1}$ by the definition of $U$.
  Deleting $U$ decreases this degree by at most $|U|\binom{a_k}{m-2}=O(cs^{m-2})=o(\rho s^{m-1})$.

  Set $N=|S|$ and $\rho_N=\rho/(2m^{m-1})$.
  Since $N\leq ms$ and $s$ is sufficiently large, we conclude that
  \[
    \delta(\mathcal F_m[S])
    \geq\tfrac12\rho s^{m-1}
    \geq\rho_NN^{m-1}.
  \]
  By \eqref{eq:left-global-missing}, $\bigl|\binom Sm\setminus\mathcal F_m[S]\bigr|=O(cs^{m-1})$.
  Since $N\sim ms$ and $c=o(\rho s)$, we have $cs^{m-1}=o(\rho_NN^m)$ and $Kc=o(\rho_NN)$.
  Taking $w_N=Kc$ and $W=S\setminus S'$ in \cref{lem:dense}, we therefore obtain a perfect matching in $\mathcal F_m[S']$.
\end{proof}

To apply \cref{lem:completion}, it remains to verify hypothesis~\textup{(ii)}.
Every member of $\mathcal X(m-k,k+1)$ has size $m+1$, so \eqref{eq:left-global-missing} implies $|\mathcal X(m-k,k+1)\setminus\mathcal F|=O(cs^{m-1})$.
This is $o(s^{m-k}c^{k+1})$ since $s^{m-k}c^{k+1}=t_{k-1}cs^{m-1}$ and $t_{k-1}\to\infty$.
Hypothesis~\textup{(i)} holds by \cref{clm:linear-completion}.
Hence, by \cref{lem:completion},
\begin{equation}\label{eq:left-matching-bound}
  D_k\leq d+o(c).
\end{equation}
In particular, $D_k=o(c)$ whenever $d=o(c)$.

We first treat $d=0$ in \cref{subsec:case-one}.
For $d>0$, \cref{subsec:global-stability} reduces the proof to $0<d=o(c)$ and $d=c+o(c)$, which are treated in \cref{subsec:case-two,subsec:case-three}, respectively.

\subsection{Case 1. Identifying the extremal family when \texorpdfstring{$d=0$}{d=0}}\label{subsec:case-one}

Suppose that $d=0$ for infinitely many terms of the sequence fixed in \cref{subsec:index-center}.
Restrict to those terms, so that $d=0$ throughout this subsection.
Since $d=|U|=0$, we have $S=A$ and $\mathcal K_k(S)=\mathcal H^k(A)$.
By extremality and \cref{clm:outside-family}, we have
\[
  |\mathcal K_k(S)\setminus\mathcal F|
  \leq|\mathcal F\setminus\mathcal K_k(S)|
  =O(D_ks^{m-1}).
\]
By \eqref{eq:left-matching-bound}, we have $D_k=o(c)$.
The perfect-matching hypothesis of \cref{lem:missing} holds by \cref{clm:linear-completion}.
Thus, for some constant $\gamma>0$ depending only on $m,k$,
\[
  |\mathcal K_k(S)\setminus\mathcal F|
  \geq\gamma D_ks^{m-k}c^k
  =\gamma D_ks^{m-1}t_{k-1}.
\]
Since $t_{k-1}\to\infty$, these upper and lower bounds force $D_k=0$ for all sufficiently large $s$.
Both set differences are then empty, so $\mathcal F=\mathcal H^k(A)$, contrary to the choice of the sequence in \cref{subsec:index-center}.
Hence, after discarding finitely many terms, we assume that $d>0$ for the remainder of the proof of \cref{thm:sublinear}.

\subsection{Reduction to the cases \texorpdfstring{$d=o(c)$ and $d=c+o(c)$}{d=o(c) and d=c+o(c)}}\label{subsec:global-stability}

To bound $|\mathcal F_m|$ in terms of $d$, we use $|S|=a_k-d$ and estimate the number of members of $\mathcal F_m$ that meet $T$.

\begin{claim}\label{clm:outside-msets}
  We have $\Delta\!\left(\mathcal F_{\leq m}\setminus\mathcal F_m[S]\right)=o(s^{m-1})$ and $|\mathcal F_m\setminus\mathcal F_m[S]|=o(cs^{m-1})$.
\end{claim}

\begin{proof}
  Fix $x\in U$.
  For $y\notin A$, let $A'=(A\setminus\{x\})\cup\{y\}$.
  By maximality of $|\mathcal F_m[A]|$ and the definition of $U$, we have
  \begin{equation}\label{eq:linear-swap}
    \deg_{\mathcal F_m[A']}(y)
    \leq\deg_{\mathcal F_m[A]}(x)
    \leq\rho s^{m-1}.
  \end{equation}
  Since $S\cup\{y\}\subseteq A'$, \eqref{eq:linear-swap} implies $\deg_{\mathcal F\cap\mathcal X(m-1,1)}(y)\leq\rho s^{m-1}$.
  For $y\in U$, we also have $\deg_{\mathcal F\cap\mathcal X(m-1,1)}(y)\leq\rho s^{m-1}$ by the definition of $U$.
  Thus, every element of $T=U\cup([n]\setminus A)$ has degree at most $\rho s^{m-1}$ in $\mathcal F\cap\mathcal X(m-1,1)$.
  An element of $S$ has degree at most $|T|\binom{|S|-1}{m-2}=O(cs^{m-2})$, so
  \begin{equation}\label{eq:small-outside-degree}
    \Delta(\mathcal F\cap\mathcal X(m-1,1))=o(s^{m-1}).
  \end{equation}
  For each $2\le q\le m$, applying \eqref{eq:left-type-estimates} with $h=0$ yields $\Delta(\mathcal X(m-q,q))=O(cs^{m-2})=o(s^{m-1})$.
  Summing over $2\le q\le m$ and using \eqref{eq:small-outside-degree} together with $\Delta(\mathcal F_{\le m-1})=O(s^{m-2})$, we obtain $\Delta(\mathcal F_{\le m}\setminus\mathcal F_m[S])=o(s^{m-1})$.
  Every member of $\mathcal F_m\setminus\mathcal F_m[S]$ meets $T$, so summing degrees over $T$ yields
  \[
    |\mathcal F_m\setminus\mathcal F_m[S]|
    \leq|T|\cdot o(s^{m-1})
    =o(cs^{m-1}).\qedhere
  \]
\end{proof}

Since $|S|=a_k-d$, \cref{clm:outside-msets} implies $|\mathcal{F}_m|\leq\binom{a_k-d}m+o(cs^{m-1})$.
We will use the following uniform estimate for the number of $m$-sets lost when an $N$-set is replaced by an $(N-z)$-subset.
For each fixed $K>0$ and all integers $N,z$ with $|N-ms|\leq Kc$ and $0\leq z\leq Kc$,
\begin{equation}\label{eq:center-layer-loss}
  \binom Nm-\binom{N-z}m
  =\sum_{j=1}^z\binom{N-j}{m-1}
  =(C_0+o(1))zs^{m-1},
\end{equation}
where $C_0=m^{m-1}/(m-1)!$.
The error is uniform because $N-j=ms+O(c)$ throughout the sum.

For the rest of this subsection, we will show that, after passing to a further subsequence, either $d=o(c)$ or $d=c+o(c)$.
We first prove the stronger conclusion $d=o(c)$ in two parameter ranges.
To this end, we compare the sizes of $\mathcal F$ and $\mathcal H^k$.
Define
\[
  V_k=\sum_{j=m+1}^n\binom nj+\binom{a_k}m.
\]
Thus, $V_k-|\mathcal H^k|$ counts the sets $E\subseteq[n]$ with $|E|>m$ and $E\notin\mathcal H^k$.

\begin{claim}\label{clm:left-small-d}
  If $k=m$, or if $k<m$ and $t_k\to0$, then $d=o(c)$.
\end{claim}

\begin{proof}
  We have $|\mathcal F_{\leq m-1}|=O(s^{m-1})=o(cs^{m-1})$ and $|\mathcal F_j|\leq\binom nj$ for $j>m$.
  Decomposing $\mathcal F$ into its layers and applying \cref{clm:outside-msets} and \eqref{eq:center-layer-loss}, we obtain
  \begin{equation}\label{eq:left-coarse-size}
    \begin{aligned}
      |\mathcal F|
       & =|\mathcal F_{\leq m-1}|+|\mathcal F_m|+\sum_{j=m+1}^n|\mathcal F_j| \\
       & \leq\sum_{j=m+1}^n\binom nj+\binom{a_k-d}m+o(cs^{m-1})               \\
       & =V_k-(C_0+o(1))ds^{m-1}+o(cs^{m-1}).
    \end{aligned}
  \end{equation}
  If $k=m$, then $|\mathcal H^m|=V_m$ by \eqref{eq:models-H}.
  Suppose now that $k<m$ and $t_k\to0$.
  By \eqref{eq:models-H}, an $(m+h)$-set with $h\geq1$ is missing from $\mathcal H^k$ exactly when it has at least $q_h$ elements outside $[a_k]$.
  Since $q_h\leq m+h$, only $1\leq h\leq L_k$ can occur.
  The cardinality estimate in \eqref{eq:left-type-estimates} applies with the set $[a_k]$, since $a_k=O(s)$ and $n-a_k=(k+1)c+1=O(c)$.
  Summing over the possible types, we obtain
  \[
    \begin{aligned}
      V_k-|\mathcal H^k|
       & =O\!\left(cs^{m-1}\sum_{h=1}^{L_k}t_k^h
      \sum_{q=q_h}^{m+h}(c/s)^{q-q_h}\right)     \\
       & =o(cs^{m-1}).
    \end{aligned}
  \]
  Here the inner sums are $O(1)$ because $c/s\to0$, and $\sum_{h=1}^{L_k}t_k^h=o(1)$ because $t_k\to0$ and $L_k$ is fixed.
  In both cases, extremality and \eqref{eq:left-coarse-size} imply $(C_0+o(1))ds^{m-1}\leq o(cs^{m-1})$.
  Hence, $d=o(c)$ as desired.
\end{proof}

When $k<m$, the subsequence chosen in \cref{subsec:index-center} satisfies $t_k\to\tau$ for some $\tau\in[0,\infty)$.
By \cref{clm:left-small-d}, we now only need to treat $k<m$ and $\tau>0$.
Set $\lambda=\tau^{1/(k+1)}$, so that $c/s^{k/(k+1)}\to\lambda\in(0,\infty)$.
Since $d=O(c)$, pass to a further subsequence on which $d/c\to\theta$ for some $\theta\geq0$.
We retain the notation $s,c,\mathcal F$ on this subsequence.
We will prove that $\theta\in\{0,1\}$ by comparing $|\mathcal F|$ with the sizes of $\mathcal H^k$ and $\mathcal H^{k+1}$.

Since $k<m$, we have $L_k\ge1$.
For $1\le h\le L_k$, define
\begin{equation}\label{eq:alpha-beta}
  \alpha_h=\frac{m^{p_h}(k+1)^{q_h}}{C_0p_h!q_h!}
  \text{ and }
  \beta_h=\frac{\alpha_h}{\alpha_1^h}.
\end{equation}
Let $x_\lambda=\alpha_1\lambda^{k+1}>0$ and $\Psi(x)=\sum_{h=1}^{L_k}\beta_hx^h$.
For $i=k,k+1$, the extremality of $\mathcal F$ implies
\begin{equation}\label{eq:critical-extremality}
  \frac{V_k-|\mathcal F|}{C_0cs^{m-1}}
  \leq \frac{V_k-|\mathcal H^i|}{C_0cs^{m-1}}.
\end{equation}
The next claim, proved in \cref{app:critical-comparison}, shows that the normalized losses of $\mathcal H^k$ and $\mathcal H^{k+1}$ in \eqref{eq:critical-extremality} tend to $\Psi(x_\lambda)$ and $1$, respectively.
If $0<\theta<1$, we will show that the loss on layer $m$ and the missing sets in the families $\mathcal X_h$ force the limit inferior of the normalized loss of $\mathcal F$ to exceed $\min\{\Psi(x_\lambda),1\}$.

\begin{claim}\label{clm:critical-comparison}
  \begin{enumerate}
    \item[\textup{(i)}] We have
      \[
        \begin{aligned}
          \frac{V_k-|\mathcal H^k|}{C_0cs^{m-1}}
           & \longrightarrow \Psi(x_\lambda), \\
          \frac{V_k-|\mathcal H^{k+1}|}{C_0cs^{m-1}}
           & \longrightarrow 1,
        \end{aligned}
      \]
      and, for each $1\leq h\leq L_k$,
      \[
        \frac{|\mathcal X_h|}{C_0cs^{m-1}}
        \longrightarrow \beta_h x_\lambda^h\left(1+\frac{\theta}{k+1}\right)^{q_h}.
      \]
    \item[\textup{(ii)}] For each $1\leq h\leq L_k$,
      \[
        \left(1-\frac{\theta q_h}{k+1+\theta}\right)_+
        \left(1+\frac{\theta}{k+1}\right)^{q_h}
        \geq(1-h^2\theta^2)_+.
      \]
    \item[\textup{(iii)}] We have $\beta_1=1$ and $0\leq h^2\beta_h\leq1$ for $1\leq h\leq L_k$.
  \end{enumerate}
\end{claim}

We now bound $V_k-|\mathcal F|$ from below in terms of $\theta$.
Fix $1\le h\le L_k$.
Each $E\in\mathcal X_h$ satisfies $|E|=m+h$ and $|E\cap T|=q_h=(k+1)h+1$, so \eqref{eq:type-split} gives
\[
  m(k+1)-w(E)=|E\cap T|-(k+1)h=1.
\]
Thus, every matching $\mathcal J\subseteq\mathcal G_h$ lies in $\mathcal F\setminus\mathcal K_k(S)$ and satisfies $|\mathcal J|=D_k(\mathcal J)\leq D_k$.
By \eqref{eq:left-matching-bound}, we obtain $\nu(\mathcal G_h)\leq D_k\leq d+o(c)$.
Since $|T|/c\to k+1+\theta$, $|S|\sim ms$, and $c=o(s)$, we have $\ell_h\geq1$ and $p_h\ell_h\leq|S|$ for all sufficiently large $s$.
Combining \cref{lem:blocks} with $|\mathcal G_h|\leq|\mathcal X_h|$ yields $|\mathcal G_h|\leq\min\{1,D_k/\ell_h\}\,|\mathcal X_h|$, and hence
\begin{equation}\label{eq:critical-product}
  |\mathcal X_h\setminus\mathcal F|=|\mathcal X_h|-|\mathcal G_h|
  \geq(1-D_k/\ell_h)_+\,|\mathcal X_h|.
\end{equation}
Since $\ell_h/c\to(k+1+\theta)/q_h$ and $D_k/c\leq\theta+o(1)$, we have $D_k/\ell_h\leq\theta q_h/(k+1+\theta)+o(1)$.
Substituting this bound together with parts~\textup{(i)} and~\textup{(ii)} of \cref{clm:critical-comparison} into \eqref{eq:critical-product}, we obtain
\[
  \begin{aligned}
    \frac{|\mathcal X_h\setminus\mathcal F|}{C_0cs^{m-1}}
     & \geq\beta_h x_\lambda^h\left(1-\frac{\theta q_h}{k+1+\theta}\right)_+
    \left(1+\frac{\theta}{k+1}\right)^{q_h}+o(1) \\
     & \geq\beta_h x_\lambda^h(1-h^2\theta^2)_++o(1).
  \end{aligned}
\]
On the $m$-layer, \cref{clm:outside-msets} and \eqref{eq:center-layer-loss} give
\[
  \binom{a_k}m-|\mathcal F_m|
  \geq\binom{a_k}m-\binom{|S|}m-o(cs^{m-1})
  =(C_0\theta+o(1))cs^{m-1}.
\]
The families $\mathcal X_h$ lie in distinct layers above $m$, and $V_k$ counts no sets below layer $m$.
Hence,
\[
  V_k-|\mathcal F|
  \geq\binom{a_k}{m}-|\mathcal F_m|
  +\sum_{h=1}^{L_k}|\mathcal X_h\setminus\mathcal F|
  -|\mathcal F_{\leq m-1}|.
\]
Since $|\mathcal F_{\leq m-1}|=O(s^{m-1})=o(cs^{m-1})$, dividing by $C_0cs^{m-1}$ yields
\begin{equation}\label{eq:normalized-count}
  \frac{V_k-|\mathcal F|}{C_0cs^{m-1}}
  \geq\theta+\sum_{h=1}^{L_k}\beta_h x_\lambda^h(1-h^2\theta^2)_++o(1).
\end{equation}
Combining \eqref{eq:critical-extremality}, part~\textup{(i)} of \cref{clm:critical-comparison}, and \eqref{eq:normalized-count}, and letting $s\to\infty$, we conclude that
\begin{equation}\label{eq:critical-inequality}
  \theta+\sum_{h=1}^{L_k}\beta_h x_\lambda^h(1-h^2\theta^2)_+
  \leq\min\{\Psi(x_\lambda),1\}.
\end{equation}

Since every summand in \eqref{eq:critical-inequality} is nonnegative, we have $\theta\leq\min\{\Psi(x_\lambda),1\}\leq1$.
To prove that $\theta\in\{0,1\}$, suppose for a contradiction that $0<\theta<1$.
Since $\beta_1=1$ by part~\textup{(iii)} of \cref{clm:critical-comparison} and all terms with $h\geq2$ in \eqref{eq:critical-inequality} are nonnegative, we obtain $\theta+x_\lambda(1-\theta^2)\leq1$.
Hence, $x_\lambda\leq1/(1+\theta)<1$.
By part~\textup{(iii)} of \cref{clm:critical-comparison},
\[
  \sum_{h=1}^{L_k}h^2\beta_h x_\lambda^h
  \leq\sum_{h=1}^{L_k}x_\lambda^h
  <\frac{x_\lambda}{1-x_\lambda}
  \leq\frac1\theta.
\]
Using $(1-h^2\theta^2)_+\geq1-h^2\theta^2$, we obtain
\[
  \theta+\sum_{h=1}^{L_k}\beta_h x_\lambda^h(1-h^2\theta^2)_+
  \geq\Psi(x_\lambda)+\theta
  -\theta^2\sum_{h=1}^{L_k}h^2\beta_h x_\lambda^h
  >\Psi(x_\lambda),
\]
contrary to \eqref{eq:critical-inequality}.
Thus, $\theta\in\{0,1\}$.
If $\theta=0$, then $0<d=o(c)$, which is treated in \cref{subsec:case-two}.
If $\theta=1$, then $d=c+o(c)$, which is treated in \cref{subsec:case-three}.

\subsection{Case 2. Ruling out \texorpdfstring{$0<d=o(c)$}{0<d=o(c)}}\label{subsec:case-two}

Assume that $0<d=o(c)$.
We compare $\mathcal F$ with $\mathcal H^k(A)$ by decomposing their size difference as
\begin{equation}\label{eq:left-size-decomposition}
  \begin{aligned}
    |\mathcal F|-|\mathcal H^k(A)|
    ={} & |\mathcal F\setminus\mathcal K_k(S)|                      \\
        & -\bigl(|\mathcal H^k(A)|-|\mathcal K_k(S)|\bigr) \\
        & -|\mathcal K_k(S)\setminus\mathcal F|.
  \end{aligned}
\end{equation}
The estimates for the first two terms use the same sum.
Define
\begin{equation}\label{eq:left-boundary-degree}
  \Lambda_s
  =\frac1{s^{m-1}}\sum_{h=1}^{L_k}
  \binom{|S|}{p_h}\binom{|T|-1}{q_h-1}.
\end{equation}

When $k<m$, since $|S|=O(s)$, $|T|=O(c)$, and $t_k=O(1)$, each summand satisfies $\binom{|S|}{p_h}\binom{|T|-1}{q_h-1}=O(s^{p_h}c^{q_h-1})=O(s^{m-1}t_k^h)=O(s^{m-1})$, so $\Lambda_s=O(1)$.
When $k=m$, the sum is empty and $\Lambda_s=0$.

We next bound the first two terms in \eqref{eq:left-size-decomposition} by the following two claims.

\begin{claim}\label{clm:left-extra-budget}
  We have
  \[
    |\mathcal F\setminus\mathcal K_k(S)|
    \leq\Lambda_sD_ks^{m-1}+o(D_ks^{m-1}).
  \]
\end{claim}

\begin{proof}
  For $1\le h\le L_k$, every $E\in\mathcal X_h$ has weight deficit
  \[
    m(k+1)-k|E|-|E\cap S|
    =q_h-(k+1)h=1.
  \]
  Thus, $\mathcal X_h$ lies outside $\mathcal K_k(S)$.
  The families $\mathcal X_h$ lie in distinct layers.
  We may therefore partition $\mathcal F\setminus\mathcal K_k(S)$ into the families $\mathcal G_h$ and the remainder
  \[
    \mathcal G'
    =(\mathcal F\setminus\mathcal K_k(S))
    \setminus\left(\bigcup_{h=1}^{L_k}\mathcal X_h\right).
  \]

  By \cref{clm:outside-msets}, $\Delta(\mathcal G'_{\leq m})=o(s^{m-1})$.
  If $E\in\mathcal G'$ has size $m+h$ with $h\geq1$, then \eqref{eq:type-split} implies $1\leq h\leq L_k$ and $|E\cap T|\geq q_h$.
  Since $E\notin\mathcal X_h$, we in fact have $|E\cap T|\geq q_h+1$.
  Such sets occur only when $k<m$.
  In that case, \eqref{eq:left-type-estimates} bounds the maximum degree of each possible type by $O(s^{m-1}c/s)=o(s^{m-1})$.
  There are only boundedly many types, so $\Delta(\mathcal G')=o(s^{m-1})$.
  Applying \cref{lem:cover}, we obtain
  \[
    |\mathcal G'|
    \leq D_k\bigl((2m-1)\Delta(\mathcal G')+1\bigr)
    =o(D_ks^{m-1}).
  \]

  Now fix $1\le h\le L_k$.
  Each member of a matching $\mathcal J\subseteq\mathcal G_h$ contributes exactly $1$ to $D_k(\mathcal J)$.
  Hence, $|\mathcal J|=D_k(\mathcal J)\leq D_k$, so $\nu(\mathcal G_h)\leq D_k$.
  Since $|T|=\Theta(c)$, $|S|\sim ms$, and $c=o(s)$, we have $\ell_h\geq1$ and $p_h\ell_h\leq|S|$ for large $s$.
  Thus, by \cref{lem:blocks}, $|\mathcal G_h|\leq D_k|\mathcal X_h|/\ell_h$.
  Using $|\mathcal X_h|=\binom{|S|}{p_h}\binom{|T|}{q_h}$, $\ell_h=|T|/q_h+O(1)$, and $\binom{|T|}{q_h}=(|T|/q_h)\binom{|T|-1}{q_h-1}$, we obtain
  \[
    |\mathcal G_h|
    \leq D_k\binom{|S|}{p_h}\binom{|T|-1}{q_h-1}(1+O(1/c))
    =D_k\binom{|S|}{p_h}\binom{|T|-1}{q_h-1}+o(D_ks^{m-1}).
  \]
  The last equality uses $\binom{|S|}{p_h}\binom{|T|-1}{q_h-1}=O(s^{m-1})$.
  Summing over $h$ in \eqref{eq:left-boundary-degree} and adding the bound on $|\mathcal G'|$ proves \cref{clm:left-extra-budget}.
\end{proof}

\begin{claim}\label{clm:left-restored-budget}
  We have
  \[
    |\mathcal H^k(A)|-|\mathcal K_k(S)|
    \geq(C_0+\Lambda_s)ds^{m-1}+o(ds^{m-1}).
  \]
\end{claim}

\begin{proof}
  Since $A=S\cup U$, we have $\mathcal K_k(S)\subseteq\mathcal H^k(A)$ by definition.
  We count members of $\mathcal H^k(A)\setminus\mathcal K_k(S)$.

  By \eqref{eq:models-H} and \eqref{eq:auxiliary-family}, the sets of size $m$ in $\mathcal H^k(A)\setminus\mathcal K_k(S)$ are exactly the $m$-subsets of $A$ meeting $U$.
  By \eqref{eq:center-layer-loss}, their number is
  \[
    \binom{a_k}m-\binom{a_k-d}m
    =(C_0+o(1))ds^{m-1}.
  \]
  For $1\leq h\leq L_k$, an $(m+h)$-set $E$ belongs to $\mathcal H^k(A)\setminus\mathcal K_k(S)$ exactly when
  \[
    |E\setminus A|\leq(k+1)h<|E\setminus S|.
  \]
  If $E\in\mathcal X_h$ meets $U$, then $|E\setminus S|=q_h=(k+1)h+1$ and $|E\setminus A|=q_h-|E\cap U|\leq(k+1)h$.
  Thus, every member of $\mathcal X_h$ meeting $U$ belongs to $\mathcal H^k(A)\setminus\mathcal K_k(S)$.
  We now count the members of $\mathcal X_h$ meeting $U$.

  There are $\binom{|S|}{p_h}$ choices for $E\cap S$.
  Since $U\subseteq T$ and $|U|=d$, the number of choices for $E\cap T$ meeting $U$ is
  \[
    \binom{|T|}{q_h}-\binom{|T|-d}{q_h}
    =\sum_{j=1}^d\binom{|T|-j}{q_h-1}
    =(1+o(1))d\binom{|T|-1}{q_h-1}.
  \]
  Here $q_h$ is fixed and $d=o(|T|)$, so the estimate for each summand is uniform over $1\leq j\leq d$.
  Multiplying by $\binom{|S|}{p_h}$, we obtain
  \[
    (1+o(1))d\binom{|S|}{p_h}\binom{|T|-1}{q_h-1}
    =d\binom{|S|}{p_h}\binom{|T|-1}{q_h-1}+o(ds^{m-1}),
  \]
  since $\binom{|S|}{p_h}\binom{|T|-1}{q_h-1}=O(s^{m-1})$.
  The families $\mathcal X_h$ lie in distinct layers.
  Therefore, by \eqref{eq:left-boundary-degree}, there are at least $\Lambda_sds^{m-1}+o(ds^{m-1})$ members above layer $m$.
  Adding the $(C_0+o(1))ds^{m-1}$ members of size $m$ proves \cref{clm:left-restored-budget}.
\end{proof}

It remains to bound the last term in \eqref{eq:left-size-decomposition}.
Since $d=o(c)$, \eqref{eq:left-matching-bound} implies $D_k=o(c)$.
Using the perfect-matching property from \cref{clm:linear-completion}, we apply \cref{lem:missing} to obtain
\[
  |\mathcal K_k(S)\setminus\mathcal F|
  \geq\gamma t_{k-1}(D_k-d)_+s^{m-1},
\]
for some fixed $\gamma>0$, using $s^{m-k}c^k=t_{k-1}s^{m-1}$.
Substituting into \eqref{eq:left-size-decomposition} and applying \cref{clm:left-extra-budget,clm:left-restored-budget}, we obtain
\begin{equation}\label{eq:left-budget}
  \frac{|\mathcal F|-|\mathcal H^k(A)|}{s^{m-1}}
  \leq-C_0d+\Lambda_s(D_k-d)
  -\gamma t_{k-1}(D_k-d)_++o(d+D_k).
\end{equation}
If $D_k\leq d$, then $(D_k-d)_+=0$ and $\Lambda_s(D_k-d)\leq0$.
If $D_k>d$, then $\gamma t_{k-1}-\Lambda_s\geq C_0$ for large $s$, since $t_{k-1}\to\infty$ and $\Lambda_s=O(1)$.
In this case $(\Lambda_s-\gamma t_{k-1})(D_k-d)\leq-C_0(D_k-d)$.
Thus, in both cases, \eqref{eq:left-budget} implies
\[
  \frac{|\mathcal F|-|\mathcal H^k(A)|}{s^{m-1}}
  \leq-C_0\max\{d,D_k\}+o(d+D_k)<0
\]
for large $s$, since $d>0$ and $d+D_k\leq2\max\{d,D_k\}$.
This contradicts the extremality of $\mathcal F$.

\subsection{Case 3. Classifying extremal families when \texorpdfstring{$d=c+o(c)$}{d=c+o(c)}}\label{subsec:case-three}

By the reduction in \cref{subsec:global-stability}, this case can occur only when $k<m$ and $t_k$ tends to a positive limit.
Thus, write $c/s^{k/(k+1)}\to\lambda\in(0,\infty)$.
Since $a_{k+1}=a_k-c$, we have $|S|=a_{k+1}+o(c)$.
We therefore compare $\mathcal F$ with $\mathcal H^{k+1}$.

Set $\sigma=c-d=o(c)$, which may be positive, zero, or negative. 
Then $|S|=a_{k+1}+\sigma$ and $|T|=(k+2)c+1-\sigma$.
We will prove that $\sigma=0$ and $\mathcal F=\mathcal H^{k+1}(S)$.

For any $B\subseteq[n]$, \eqref{eq:auxiliary-family} shows that the members of $\mathcal K_{k+1}(B)$ of size at most $m$ are exactly the $m$-subsets of $B$.
If $|B|=a_{k+1}$, then $\mathcal K_{k+1}(B)=\mathcal H^{k+1}(B)$ by \eqref{eq:models-H}.
Every $E\in\mathcal K_k(S)$ has $|E|\geq m$.
Hence, by \eqref{eq:auxiliary-family},
\[
  (k+1)|E|+|E\cap S|
  \geq m(k+1)+|E|
  \geq m(k+2),
\]
so $\mathcal K_k(S)\subseteq\mathcal K_{k+1}(S)$.

For $i\in\{k,k+1\}$ and a matching $\mathcal J\subseteq\mathcal F\setminus\mathcal K_i(S)$, write
\[
  D_i(\mathcal J)
  =\sum_{E\in\mathcal J}
  \bigl(|E\cap T|-(i+1)(|E|-m)\bigr).
\]
The summand equals $m(i+1)-i|E|-|E\cap S|$ since $|E\cap S|=|E|-|E\cap T|$, so this definition is consistent with \eqref{eq:matching-deficit}.
For each $i$, let $D_i$ be the maximum of $D_i(\mathcal J)$ over all such matchings, including the empty matching.
Choose a matching $\mathcal J_{k+1}\subseteq\mathcal F\setminus\mathcal K_{k+1}(S)$ attaining $D_{k+1}$.
Since $\mathcal K_k(S)\subseteq\mathcal K_{k+1}(S)$, we also have $\mathcal J_{k+1}\subseteq\mathcal F\setminus\mathcal K_k(S)$.
Summing over the members of $\mathcal J_{k+1}$, we obtain
\[
  D_{k+1}=\frac{k+2}{k+1}D_k(\mathcal J_{k+1})
  -\frac1{k+1}\sum_{E\in\mathcal J_{k+1}}|E\cap T|\leq\frac{k+2}{k+1}D_k=O(c),
\]
where the last estimate follows from \eqref{eq:left-matching-bound} and $d=c+o(c)$.
To compare the sizes of $\mathcal F$ and $\mathcal K_{k+1}(S)$, write $\mathcal M_{k+1}=\mathcal K_{k+1}(S)\setminus\mathcal F$ and $\mathcal E_{k+1}=\mathcal F\setminus\mathcal K_{k+1}(S)$.

\begin{claim}\label{clm:right-size-comparison}
  We have $|\mathcal E_{k+1}|=o(D_{k+1}s^{m-1})$ and
  \[
    |\mathcal K_{k+1}(S)|
    -|\mathcal H^{k+1}|
    =(C_0+o(1))\sigma s^{m-1}.
  \]
\end{claim}

\begin{proof}
  By \cref{clm:outside-msets}, the family $(\mathcal E_{k+1})_{\leq m}=\mathcal F_{\leq m}\setminus\mathcal F_m[S]$ has maximum degree $o(s^{m-1})$.
  For a set $B$ with $|B|=ms+O(c)$, let
  \[
    \mathcal R(B)
    =\{E\subseteq[n]:|E|>m\text{ and }E\notin\mathcal K_{k+1}(B)\}.
  \]
  If $E\in\mathcal R(B)$ has size $m+h$ and $q=|E\setminus B|$, then \eqref{eq:type-split} at index $k+1$ implies $(k+2)h+1\leq q\leq m+h$.
  Thus, $1\leq h\leq\lfloor(m-1)/(k+1)\rfloor$.
  Only boundedly many types occur, and none occur when $k+1=m$.
  Also, $|B|=O(s)$ and $|[n]\setminus B|=O(c)$.
  Since $t_{k+1}=t_kc/s\to0$, \eqref{eq:left-type-estimates} at index $k+1$ bounds the maximum degree of each type by $O(s^{m-1}t_{k+1})$.
  Hence, $\Delta(\mathcal R(B))=o(s^{m-1})$.
  Taking $B=S$ and including the members of size at most $m$, we obtain $\Delta(\mathcal E_{k+1})=o(s^{m-1})$.
  Applying \cref{lem:cover} at index $k+1$, we obtain
  \[
    |\mathcal E_{k+1}|
    \leq D_{k+1}\bigl((2m-1)\Delta(\mathcal E_{k+1})+1\bigr)
    =o(D_{k+1}s^{m-1}).
  \]

  Choose an $a_{k+1}$-set $B_0$ contained in $S$ if $\sigma\geq0$ and containing $S$ if $\sigma<0$.
  By \eqref{eq:models-H}, $|\mathcal K_{k+1}(B_0)|=|\mathcal H^{k+1}|$.
  Write $B_-=S\cap B_0$, $B_+=S\cup B_0$, and $W=B_+\setminus B_-$.
  Then $|W|=|\sigma|$.
  Enlarging the center from $B_-$ to $B_+$ adds exactly the $m$-subsets of $B_+$ meeting $W$ to layer $m$.
  By \eqref{eq:center-layer-loss}, their number is
  \[
    \binom{|B_+|}m-\binom{|B_-|}m
    =(C_0+o(1))|\sigma|s^{m-1}.
  \]
  Every larger set added belongs to $\mathcal R(B_-)$ and meets $W$.
  Indeed, a set disjoint from $W$ has the same weight for both centers.
  At most $|W|\Delta(\mathcal R(B_-))=o(|\sigma|s^{m-1})$ larger sets are therefore added.
  The total change in size is $(C_0+o(1))|\sigma|s^{m-1}$.
  Since $S$ and $B_0$ are nested and $|S|-|B_0|=\sigma$, we conclude that
  \[
    |\mathcal K_{k+1}(S)|-|\mathcal K_{k+1}(B_0)|
    =(C_0+o(1))\sigma s^{m-1}.
  \]
  Substituting the identity $|\mathcal K_{k+1}(B_0)|=|\mathcal H^{k+1}|$ from \eqref{eq:models-H} proves the second assertion of \cref{clm:right-size-comparison}.
\end{proof}

We next compare upper and lower bounds on $|\mathcal M_{k+1}|$ to determine the sign of $\sigma$.
By definition, $|\mathcal M_{k+1}|=|\mathcal K_{k+1}(S)|-|\mathcal F|+|\mathcal E_{k+1}|$.
By extremality, we have $|\mathcal F|\geq|\mathcal H^{k+1}|$.
Thus, \cref{clm:right-size-comparison} yields
\begin{equation}\label{eq:right-missing-upper}
  |\mathcal M_{k+1}|
  \leq(C_0+o(1))\sigma s^{m-1}
  +o(D_{k+1}s^{m-1}).
\end{equation}
In particular, $|\mathcal M_{k+1}|=o(cs^{m-1})$ because $\sigma=o(c)$ and $D_{k+1}=O(c)$.

Since $|S|=a_{k+1}+\sigma$, we check the hypotheses of \cref{lem:completion} at index $k+1$.
Every member of $\mathcal X(m-k-1,k+2)$ has weight $m(k+2)$ at this index, so $\mathcal X(m-k-1,k+2)\setminus\mathcal F\subseteq\mathcal M_{k+1}$.
Since $s^{m-k-1}c^{k+2}\sim\lambda^{k+1}cs^{m-1}$ and $\lambda>0$, the bound $|\mathcal M_{k+1}|=o(cs^{m-1})$ verifies hypothesis~\textup{(ii)} of \cref{lem:completion} at index $k+1$.
With the perfect-matching hypothesis supplied by \cref{clm:linear-completion}, \cref{lem:completion} implies $D_{k+1}\leq-\sigma+o(c)=o(c)$.
Now both $-\sigma$ and $D_{k+1}$ are $o(c)$, so \cref{lem:missing} implies
\[
  |\mathcal M_{k+1}|
  \geq\gamma(D_{k+1}+\sigma)_+s^{m-k-1}c^{k+1}
\]
for some fixed $\gamma>0$.
Take $\gamma_\lambda=\tfrac12\min\{\gamma\lambda^{k+1},C_0\}$.
Since $s^{m-k-1}c^{k+1}\sim\lambda^{k+1}s^{m-1}$, combining the lower bound with \eqref{eq:right-missing-upper} yields, for all sufficiently large $s$,
\begin{equation}\label{eq:right-signed-budget}
  \gamma_\lambda(D_{k+1}+\sigma)_+
  \leq\frac{|\mathcal M_{k+1}|}{s^{m-1}}
  \leq(C_0+o(1))\sigma+o(D_{k+1}).
\end{equation}
Using $(D_{k+1}+\sigma)_+\geq D_{k+1}+\sigma$ and rearranging, we obtain
\[
  (\gamma_\lambda-o(1))D_{k+1}
  \leq(C_0-\gamma_\lambda+o(1))\sigma.
\]
The two coefficients tend to the positive constants $\gamma_\lambda$ and $C_0-\gamma_\lambda$, respectively.
Since $D_{k+1}\geq0$, it follows that $\sigma\geq0$ for all sufficiently large $s$ and $D_{k+1}=O(\sigma)$.

It remains to show that $\sigma=0$.
To rule out $\sigma\geq1$ in \cref{clm:right-no-surplus}, we need a lower bound on $|\mathcal M_{k+1}\cap\mathcal X(m-k-1,k+2)|$ in terms of $C_0s^{m-1}$.
We first prove the required asymptotic comparison.

\begin{claim}\label{clm:right-crossover}
  For every integer sequence $t=(k+2)c+o(c)$, we have
  \[
    \frac{\binom{|S|}{m-k-1}\binom{t}{k+1}}
    {C_0s^{m-1}}
    \longrightarrow R_{k+1}(\lambda)
    =\frac{m^{m-k-1}(k+2)^{k+1}\lambda^{k+1}}
    {C_0(m-k-1)!(k+1)!}>1.
  \]
\end{claim}

\begin{proof}
  The limit follows from $|S|\sim ms$, $t\sim(k+2)c$, and $c^{k+1}/s^k\to\lambda^{k+1}$.
  To see that it exceeds $1$, recall $\alpha_h$ and $\beta_h$ from \eqref{eq:alpha-beta}, together with $x_\lambda=\alpha_1\lambda^{k+1}$ and $\Psi(x_\lambda)=\sum_{h=1}^{L_k}\beta_h x_\lambda^h$. 
  Since $\theta=1$ in Case~3, \eqref{eq:critical-inequality} implies $\Psi(x_\lambda)\geq1$.
  If $x_\lambda\leq1/2$, then $\beta_h\leq1$ by part~\textup{(iii)} of \cref{clm:critical-comparison}, and hence $\Psi(x_\lambda)\leq\sum_{h=1}^{L_k}2^{-h}<1$.
  Thus, $x_\lambda>1/2$.
  Substituting $p_1=m-k-1$ and $q_1=k+2$ into the definition of $\alpha_1$, we obtain
  \[
    R_{k+1}(\lambda)
    =x_\lambda\left(1+\frac1{k+1}\right)^{k+2}
    >2x_\lambda>1,
  \]
  where the first inequality follows from Bernoulli's inequality.
\end{proof}
We now use the inequality $R_{k+1}(\lambda)>1$ to rule out $\sigma>0$.
\begin{claim}\label{clm:right-no-surplus}
  For all sufficiently large $s$ on the chosen subsequence, $\sigma=0$.
\end{claim}

\begin{proof}
  Suppose that $\sigma$ does not eventually vanish.
  Since $\sigma$ is an eventually nonnegative integer, pass to a further subsequence on which $\sigma\geq1$.
  We construct an $s$-matching using sets of types $(m-k,k+1)$ and $(m-k-1,k+2)$, together with $m$-subsets of $S$.
  By \eqref{eq:right-signed-budget} and $D_{k+1}=O(\sigma)$, we have
  \begin{equation}\label{eq:surplus-upper}
    |\mathcal M_{k+1}|
    \leq(C_0+o(1))\sigma s^{m-1}.
  \end{equation}
  By \cref{clm:right-crossover}, we may fix $0<\varepsilon<1$ and $\kappa>1$ such that $\kappa<(1-\varepsilon)^2R_{k+1}(\lambda)$.

  For $B\in\binom T{k+2}$, its \emph{extensions} are the sets $B\cup P$ with $P\in\binom S{m-k-1}$.
  When $k+1=m$, we have $\binom S0=\{\emptyset\}$, so the only extension of $B$ is $B$ itself.
  Call $B$ \emph{good} if at least $\varepsilon\binom{|S|}{m-k-1}$ of its extensions belong to $\mathcal F$, and \emph{bad} otherwise.
  Let $\mathcal L$ be the family of good blocks.
  Every extension belongs to $\mathcal X(m-k-1,k+2)\subseteq\mathcal K_{k+1}(S)$.
  Thus, each bad block accounts for at least $(1-\varepsilon)\binom{|S|}{m-k-1}$ missing sets.
  These families of missing sets are disjoint for distinct blocks, because the block of an extension $E$ is determined by $E\cap T$.
  Hence, by \eqref{eq:surplus-upper} and $s^k=\Theta(c^{k+1})$, we have
  \begin{equation}\label{eq:surplus-missing-blocks}
    \left|\binom T{k+2}\setminus\mathcal L\right|
    \leq
    \frac{|\mathcal M_{k+1}|}
    {(1-\varepsilon)\binom{|S|}{m-k-1}}
    =O(\sigma c^{k+1}).
  \end{equation}

  Let $Z=\{z\in T:\deg_{\mathcal L}(z)\leq\varepsilon\binom{|T|-1}{k+1}\}$ and write $g=|Z|$.
  Every $z\in Z$ belongs to at least $(1-\varepsilon)\binom{|T|-1}{k+1}=\Omega(c^{k+1})$ bad blocks.
  Since each bad block contains at most $k+2$ elements of $Z$, \eqref{eq:surplus-missing-blocks} implies $g=O(\sigma)=o(c)$.
  For each $z\in Z$, exactly $\binom{|T|-g}{k+1}$ blocks satisfy $B\cap Z=\{z\}$, and at most $\varepsilon\binom{|T|-1}{k+1}$ of them are good.
  Counting the missing extensions of the remaining blocks and summing over their unique element in $Z$, we obtain
  \[
    |\mathcal M_{k+1}\cap\mathcal X(m-k-1,k+2)|
    \geq g(1-\varepsilon)\binom{|S|}{m-k-1}
    \left[
      \binom{|T|-g}{k+1}
      -\varepsilon\binom{|T|-1}{k+1}
      \right].
  \]
  Since $|T|=(k+2)c+1-\sigma$ and $g=o(c)$, both $t=|T|-g$ and $t=|T|-1$ satisfy the hypothesis of \cref{clm:right-crossover}.
  Thus, the coefficient of $g$ on the right, divided by $C_0s^{m-1}$, tends to $(1-\varepsilon)^2R_{k+1}(\lambda)>\kappa$.
  Multiplying by $g\geq0$, we obtain, for all sufficiently large $s$,
  \begin{equation}\label{eq:surplus-star-cost}
    |\mathcal M_{k+1}\cap\mathcal X(m-k-1,k+2)|
    \geq\kappa C_0gs^{m-1}.
  \end{equation}

  We next cover elements of $Z$ with sets of type $(m-k,k+1)$.
  Every set of this type has weight $(k+1)(m+1)+(m-k)=m(k+2)+1$ and hence belongs to $\mathcal K_{k+1}(S)$.
  For $z\in Z$, let $\mathcal T_z=\{E\in\mathcal X(m-k,k+1):E\cap Z=\{z\}\}$.
  Choose a maximal matching $\mathcal J_0$ in $\bigcup_{z\in Z}(\mathcal F\cap\mathcal T_z)$.
  Let $Z_0=Z\setminus V(\mathcal J_0)$ and $r=|Z_0|$.
  Each member of $\mathcal J_0$ covers exactly one element of $Z$, so $|\mathcal J_0|=g-r$.
  For $z\in Z_0$, every member of $\mathcal T_z$ disjoint from $V(\mathcal J_0)$ is missing.
  Indeed, a present member could be added to $\mathcal J_0$.

  Each $\mathcal T_z$ has size $b_0=\binom{|S|}{m-k}\binom{|T|-g}k$.
  For $z\in Z_0$, the element $z$ is uncovered and $|V(\mathcal J_0)|=O(g)=o(c)$.
  At most an $O(g/s+g/c)=o(1)$ fraction of the $b_0$ choices therefore meets $V(\mathcal J_0)$.
  The families $\mathcal T_z$ are pairwise disjoint, so the uncovered elements account for at least $rb_0/2$ missing sets for large $s$.
  This count concerns type $(m-k,k+1)$, and \eqref{eq:surplus-star-cost} counts missing sets of type $(m-k-1,k+2)$.
  The two families are disjoint.
  Since $b_0/s^{m-1}=\Theta(s/c)\to\infty$, adding their sizes yields
  \[
    |\mathcal M_{k+1}|
    \geq\kappa C_0gs^{m-1}+\frac{rb_0}{2}
    \geq\kappa C_0(g+kr)s^{m-1}.
  \]
  Comparing with \eqref{eq:surplus-upper} and using $\kappa>1$ and $\sigma\geq1$, we obtain
  \begin{equation}\label{eq:surplus-budget}
    g+kr<\sigma.
  \end{equation}

  We now extend $\mathcal J_0$ to an $s$-matching covering $[n]\setminus Z_0$.
  Suppose that $N$ members have size $m+1$ and that the remaining $s-N$ are $m$-subsets of $S$.
  Covering all $n-r$ elements requires $ms+N=n-r$, so we take $N=c-r$.
  Let $I$ be the number of sets of type $(m-k,k+1)$ among the $N$ sets of size $m+1$.
  Then the remaining $N-I$ sets have type $(m-k-1,k+2)$.
  Covering $T\setminus Z_0$ then requires
  \[
    (k+1)I+(k+2)(N-I)=|T|-r.
  \]
  Substituting $|T|=(k+2)c+1-\sigma$ and $N=c-r$, we obtain $I=\sigma-1-(k+1)r$.
  By integrality and \eqref{eq:surplus-budget},
  \[
    I-|\mathcal J_0|=\sigma-1-(g+kr)\geq0.
  \]
  Also, $r\leq g=o(c)$ and $0\leq I\leq\sigma-1=o(c)$.
  Hence, $N\sim c$ and $I<N$ for all sufficiently large $s$.

  Starting with $\mathcal J_0$, add $I-|\mathcal J_0|$ members of $\mathcal F\cap\mathcal X(m-k,k+1)$, one at a time, each avoiding $Z$ and all elements already covered by the matching.
  At each step only $O(\sigma)=o(c)$ elements are excluded.
  There are still $\Theta(s^{m-k}c^{k+1})=\Theta(s^m)$ sets of type $(m-k,k+1)$ avoiding the excluded elements, all of which belong to $\mathcal K_{k+1}(S)$.
  By \eqref{eq:surplus-upper}, only $O(\sigma s^{m-1})=o(s^m)$ members of $\mathcal K_{k+1}(S)$ are missing.
  Thus, at every step $\mathcal F$ contains a set of type $(m-k,k+1)$ that avoids the excluded elements.
  Let $V'$ be the set of elements of $T\setminus Z_0$ left uncovered by the $I$ sets.
  Since $\mathcal J_0$ covers $Z\setminus Z_0$, we have $V'\subseteq T\setminus Z$.
  By the choice of $I$,
  \begin{equation}\label{eq:surplus-outside-balance}
    |V'|=|T|-r-(k+1)I=(k+2)(N-I).
  \end{equation}

  To partition $V'$ into good blocks, we apply \cref{lem:dense} to $\mathcal L[V']$.
  Since $V'\subseteq T\setminus Z$, every $v\in V'$ lies in more than $\varepsilon\binom{|T|-1}{k+1}$ good blocks.
  At most $|T\setminus V'|\binom{|T|-2}{k}$ of the good blocks containing $v$ meet $T\setminus V'$.
  Since $|T\setminus V'|=r+(k+1)I=O(\sigma)=o(c)$, we have $\delta(\mathcal L[V'])=\Omega(c^{k+1})$.
  By \eqref{eq:surplus-missing-blocks}, only $O(\sigma c^{k+1})=o(c^{k+2})$ blocks in $\binom{V'}{k+2}$ are bad.
  Since $|V'|\sim(k+2)c$ and $k+2$ divides $|V'|$ by \eqref{eq:surplus-outside-balance}, \cref{lem:dense} with $W=\emptyset$ provides a partition of $V'$ into $N-I$ good blocks.

  Extend the good blocks one at a time to disjoint members of $\mathcal F$ avoiding the first $I$ sets.
  At each step the elements of the current block are unused, and only $O(c)$ elements of $S$ have been used.
  Each used element of $S$ excludes a fraction $(m-k-1)/|S|$ of the extensions.
  The total fraction excluded is therefore $O(c/s)=o(1)$.
  Since a good block has at least an $\varepsilon$ fraction of present extensions, a present extension is available at every step.

  The resulting $N$ sets of size $m+1$ cover $T\setminus Z_0$ and avoid $Z_0$.
  Let $S'$ be the set of unused elements of $S$.
  Counting the uncovered elements, we obtain
  \[
    |S'|=n-r-(m+1)N=m(s-N).
  \]
  Also, $|S\setminus S'|\leq(m+1)N=O(c)$.
  Thus, by \cref{clm:linear-completion}, there is a partition of $S'$ into $s-N$ members of $\mathcal F_m[S]$.
  Together with the $N$ larger sets, they form an $s$-matching in $\mathcal F$, a contradiction.
\end{proof}

By \cref{clm:right-no-surplus}, $\sigma=0$ for all sufficiently large $s$ on the chosen subsequence.
Hence, $|S|=a_{k+1}$, and $D_{k+1}=0$ since $D_{k+1}=O(\sigma)$ by \eqref{eq:right-signed-budget}.
If $E\in\mathcal F\setminus\mathcal K_{k+1}(S)$, then the matching $\{E\}$ has positive weight deficit, contradicting $D_{k+1}=0$.
Thus, $\mathcal F\subseteq\mathcal K_{k+1}(S)=\mathcal H^{k+1}(S)$.
Since $\nu(\mathcal H^{k+1}(S))<s$, extremality gives $|\mathcal F|\ge|\mathcal H^{k+1}(S)|$, and hence $\mathcal F=\mathcal H^{k+1}(S)$.

\subsection{Completion of the proof}

By \cref{subsec:case-one,subsec:global-stability}, after passing to a subsequence, we have either $0<d=o(c)$ or $d=c+o(c)$.
The first alternative contradicts the extremality of $\mathcal F$ by \cref{subsec:case-two}.
In the second alternative, \cref{subsec:case-three} implies $\mathcal F=\mathcal H^{k+1}(S)$ with $|S|=a_{k+1}$ for all sufficiently large $s$.
This contradicts the choice of the sequence in \cref{subsec:index-center}, and hence proves \cref{thm:sublinear}.

\section{Bounded residues and equality before shifting} \label{sec:bounded}

For fixed $m\geq2$ and $c\geq1$, Kupavskii and Sokolov~\cite[Theorem~1]{KS} proved $e(n, s) = |\HH^1|$ for all sufficiently large $s$.
They identified $\HH^1$ as the unique \emph{shifted} extremal family when $c\geq2$ and $\HH^0$ and $\HH^1$ as the only shifted extremal families when $c=1$.
In this section we classify all (not necessarily shifted) extremal families.

For $1\le i<j\le n$ and $A\subseteq[n]$, define the $(i\leftarrow j)$-shift of $A$ by
\[
  \mathrm{sh}_{i\leftarrow j}(A)\coloneqq
  \begin{cases}
    A & \text{if } i\in A \text{ or } j\notin A,\\
    (A\setminus\{j\})\cup\{i\} & \text{if } i\notin A \text{ and } j\in A.
  \end{cases}
\]
For $\mathcal F\subseteq2^{[n]}$, form $\mathrm{sh}_{i\leftarrow j}(\mathcal F)$ by replacing each $E\in\mathcal F$ with $\mathrm{sh}_{i\leftarrow j}(E)$ whenever $\mathrm{sh}_{i\leftarrow j}(E)\notin\mathcal F$.
We call $\mathcal F$ \emph{shifted} if $\mathrm{sh}_{i\leftarrow j}(\mathcal F)=\mathcal F$ for every $1\leq i<j\leq n$.
It is well-known (see \cite{F3}) that shifting preserves cardinality and cannot increase the matching number and that any family may be transformed into a shifted family by a sequence of shifts.

\begin{lemma}\label{lem:inverse-shift}
Let $m\ge2$, $s\ge3$, $0\le k\le m$, and $0\le c\le s-2$ be integers with $a_k=ms-kc-1\ge2m$.
Set $n=ms+c$ and fix integers $1\le i<j\le n$.
If $\mathcal F\subseteq 2^{[n]}$ satisfies $\nu(\mathcal F)<s$ and $\mathrm{sh}_{i\leftarrow j}(\mathcal F)=\HH^k(A)$ for some $a_k$-set $A$, then $\mathcal F=\HH^k(B)$, where $B$ is either $A$ or the image of $A$ under the transposition of $i$ and $j$.
\end{lemma}
\begin{proof}
A shift fixes membership of sets containing both or neither of $i,j$ and for each $T$ avoiding them, it also preserves how many of $T\cup\{i\},T\cup\{j\}$ are present.
If $i, j$ are either both in $A$, or both outside of $A$, then for any $T \subseteq [n] \setminus \{i, j\}$ sets $T\cup\{i\}$ and $T\cup\{j\}$ are either both present or both absent in $\HH^k(A)$.
Therefore, in this case the shift does not change the family and $\mathcal F = \HH^k(A)$.
The case $i\notin A$, $j\in A$ is impossible, since any shift does not change the image of this shift, whereas for any $(m-1)$-subset $T$ of $A\setminus\{j\}$ we have $T\cup\{j\} \in \HH^k(A)$ and $T\cup\{i\} \notin \HH^k(A)$.
The only remaining case is $i\in A$, $j\notin A$.

Set $U=A\setminus\{i\}$ and $V=[n]\setminus(A\cup\{j\})$.
Let
\begin{equation}
    \label{eq:inverse-trace}
    \mathcal{T} = \{T \in 2^{[n] \setminus \{i, j\}}: (k+1)|T \cap U| + k|T\cap V|=(m-1)(k+1)\}.
\end{equation}
Fix $T\subseteq[n]\setminus\{i,j\}$.
If $T\notin\mathcal T$, then $T\cup\{i\}$ and $T\cup\{j\}$ are either both present or both absent in $\HH^k(A)$, so their membership is unchanged by the shift.
If $T\in\mathcal T$, then $T\cup\{i\}\in\HH^k(A)$ and $T\cup\{j\}\notin\HH^k(A)$, so exactly one of the two sets belongs to $\mathcal F$.
Let $\mathcal{T}_1 = \{T \in \mathcal{T}: T \cup \{i\} \in \mathcal{F}\}$ and $\mathcal{T}_2 = \mathcal{T} \setminus \mathcal{T}_1 = \{T \in \mathcal{T}: T \cup \{j\} \in \mathcal{F}\}$.
We will prove that either $\mathcal{T}_1$ or $\mathcal{T}_2$ is empty.

First, suppose there are two disjoint sets $T_1 \in \mathcal{T}_1$ and $T_2 \in \mathcal{T}_2$.
For $r\in\{1,2\}$, set $h_r = |T_r| - (m-1)$.
By \eqref{eq:inverse-trace}, we have $h_r \geq 0$,
\[|T_r\cap U|=m-1-kh_r \text{ and } |T_r\cap V|=(k+1)h_r.\]
Since $T_1,T_2$ are disjoint and $|V|=(k+1)c$, we have $h_1+h_2\leq c$.
Thus, for $t = c - h_1 - h_2$, we have $0\leq t\leq c\leq s-2$,
\[|U \setminus (T_1 \cup T_2)| = m(s-2) - kt \text{ and } |V \setminus (T_1 \cup T_2)| = (k+1)t.\]
Partition $V \setminus (T_1 \cup T_2)$ into $t$ groups of size $k+1$, and append $m-k$ vertices of $U \setminus (T_1 \cup T_2)$ to each.
Partition the remaining $m(s-2-t)$ vertices of $U \setminus (T_1 \cup T_2)$ into $s-2-t$ sets of size $m$.
All these $(s-2)$ sets lie in $\mathcal{H}^{k}(A)$.
They avoid $i,j$, so they were not changed by shift and also lie in $\mathcal{F}$.
Together with $T_1 \cup \{i\}$ and $T_2 \cup \{j\}$ they give an $s$-matching in $\F$, a contradiction.

Hence, no member of $\mathcal T_1$ is disjoint from a member of $\mathcal T_2$.
It suffices to show that the disjointness graph of $\mathcal T$ is connected.
By \eqref{eq:inverse-trace}, every $(m-1)$-subset of $U$ belongs to $\mathcal T$.
Any two such sets can be joined by successive single-element replacements.
The union of two consecutive sets in this sequence has size $m$.
Since $|U|=ms-kc-2\geq2m-1$, we can choose an $(m-1)$-subset of $U$ disjoint from both sets, giving a path of length two between them in the disjointness graph.
Every other $T \in \mathcal{T}$ has at most $m-1$ vertices in $U$, so it is disjoint from one of these $(m-1)$-subsets of $U$.
Therefore, at least one of $\mathcal T_1$ and $\mathcal T_2$ is empty.
If $\mathcal{T}_2$ is empty, then $\mathcal{F} = \HH^k(A)$ and if $\mathcal{T}_1$ is empty, then $\mathcal{F} = \HH^k((A\setminus\{i\})\cup\{j\})$.
\end{proof}

\begin{proof}[Proof of \cref{thm:bounded}]
First, let $c\geq1$.
Shift an extremal family until it is shifted.
By the equality statement of \cite[Theorem~1]{KS}, after the shifts the family turns into $\HH^{1}([ms-c-1])$ for $c \geq 2$ and into either $\HH^{1}([ms-c-1])$ or $\HH^{0}([ms-1])$ for $c = 1$.
Reverse the shifts one by one.
For fixed $m,c$, the conditions $c\leq s-2$ and $ms-c-1\geq2m$ hold for all sufficiently large $s$.
Therefore, \cref{lem:inverse-shift} implies that in each step of inverse shifting the family equals $\HH^{k}(A)$ with the same $k$ and $|A|$ as for the initial family.
Thus, every extremal family is a relabelled copy of $\HH^1$ if $c\geq2$, and a relabelled copy of $\HH^0$ or $\HH^1$ if $c=1$.

Now let $c=0$.
If a family with no $s$-matching contains $\emptyset$, it omits some singleton $\{x\}$ since $n\ge s$.
Replacing $\emptyset$ by $\{x\}$ preserves the size and cannot increase the matching number, since a matching using $\{x\}$ can use $\emptyset$ in its place.
For the upper bound, we may therefore assume $\emptyset\notin\F$.
Add a new coordinate $n+1$ and take
\[\widehat\F=\{E:E\in\F\}\cup\{E\cup\{n+1\}:E\in\F\}.
\]
Deleting $n+1$ from the members of a matching in $\widehat\F$ gives pairwise disjoint nonempty members of $\F$, which are necessarily distinct.
Hence, $\nu(\widehat\F)<s$.
The $c=1$ result thus bounds $|\widehat\F| = 2|\F|$ by $|\HH^0_{[n+1]}| = 2|\HH^0_{[n]}|$, where $\HH^0_{[N]}$ denotes $\HH^0$ on ground set $[N]$.
This proves the divisible-case formula $e(ms,s)=|\HH^0|$ of Kleitman~\cite{Kleitman}.

For equality, $\widehat\F$ is $\HH^0$ or $\HH^1$ at residue one.
Membership of $\widehat\F$ is independent of the coordinate $n+1$.
Every coordinate affects membership in $\HH^1$ and coordinates inside $A$ affect membership in $\HH^0(A)$.
Thus, $\widehat\F=\HH^0(A)$, and $n+1 \notin A$.
Deleting $n+1$ gives the asserted family on $[n]$.
If an extremal family contained $\emptyset$, the replacement above would give an extremal family containing a singleton, whereas every member of $\HH^0(A)$ contains at least $m$ elements of $A$.

\end{proof}

\section{The linear range}\label{lin:section}

In this section, we prove \cref{thm:linear}.
We use layer comparisons and bounds on the total size shortfall of a matching, as in \cite{KSMore,CW0}, together with the matching and stability results of Chi, Sun and Wang~\cite{CSW}.

Fix $m\geq3$ and $0<\varepsilon<1$.
Throughout this section, we assume that
\[
  \varepsilon s\leq c<s, \text{ }
  n=ms+c=(m+1)s-\ell \text{ and } \ell=s-c.
\]
A \emph{cover} is a set meeting every member of a family.
We write $\tau(\mathcal H)$ for the minimum size of a cover of $\mathcal H$.
For $A\subseteq[n]$ and $r\geq1$, set
\[
  \mathcal S_r(A)=\{E\in\tbinom{[n]}r:E\cap A\ne\emptyset\}.
\]
Thus, $\PP_m(A)=\mathcal S_m(A)$ when $|A|=\ell-1$.
The $m$-element members of $\HH^m(Q)$ are precisely $\binom Qm$ when $|Q|=m\ell-1$.
Both candidates contain every set of size at least $m+1$.

\subsection{Stability for the Erd\H{o}s Matching Conjecture}

\begin{theorem}[Chi, Sun and Wang~{\cite[Theorem~1.4]{CSW}}]
  \label{lin:value}
  For fixed $r\geq3$ and all sufficiently large $s$, if $\G\subseteq\binom{[n]}r$, $n\geq rs$, and $\nu(\G)<s$, then
  \begin{equation}
    \label{eq:EMC_RHS}
    |\G|\leq\max\left\{
    \binom{rs-1}{r},\,
    \binom nr-\binom{n-s+1}{r}\right\}.
  \end{equation}
\end{theorem}

For $n\geq rs$, denote the bound in \eqref{eq:EMC_RHS} by
\[
  \Phi(n,s,r)=\max\left\{\binom{rs-1}r,
  \binom nr-\binom{n-s+1}r\right\}.
\]
The transition between the two terms is determined by the unique solution $\rho_r>r$ of
\[
  \rho_r^r-(\rho_r-1)^r=r^r.
\]
Indeed, for fixed $R\geq r$ and $n=Rs+O(1)$, their leading terms are
\[
  \binom{rs-1}r=\frac{r^r}{r!}s^r+O_r(s^{r-1}) \text{ and }
  \binom nr-\binom{n-s+1}r
  =\frac{R^r-(R-1)^r}{r!}s^r+O_{r,R}(s^{r-1}),
\]
respectively.
The function $x^r-(x-1)^r$ is strictly increasing for $x\geq r$.
At $x=r$ it is less than $r^r$, whereas at $x=r+1/2$,
\[
  \frac{(r+1/2)^r-(r-1/2)^r}{r^r}
  =\left(1+\frac1{2r}\right)^r-
  \left(1-\frac1{2r}\right)^r>1.
\]
The odd terms of the binomial expansion start with $1$ and include a positive cubic term.
Hence, for $r\geq3$,
\begin{equation}\label{lin:rho}
  r<\rho_r<r+\frac12.
\end{equation}

The matching bound alone does not control the smaller layers.
We also need the following consequence of stability for the EMC.

\begin{theorem}[Chi, Sun and Wang~{\cite[Lemma~8.3]{CSW}}]\label{lin:stability}
  Fix $r\geq3$.
  Suppose that $n\geq rs$ and $\G\subseteq\binom{[n]}r$ satisfies $\nu(\G)<s$ and $|\G|\geq\Phi(n,s,r)-o(n^r)$.
  For every sufficiently large $n$, at least one of the following statements holds.
  \begin{enumerate}[label=\textup{(\roman*)}]
    \item $|\mathcal S_r(A)\setminus\G|=o(n^r)$ for some $(s-1)$-set $A$.
    \item $n\leq(\rho_r+o(1))(s-1)$ and $|\binom Qr\setminus\G|=o(n^r)$ for some $(rs-1)$-set $Q$.
  \end{enumerate}
\end{theorem}

We will also need the following stability.
\begin{theorem}[Chi, Sun and Wang~{\cite[Theorem~8.8]{CSW}}]
  \label{lin:near-clique}
  For fixed $r\geq3$, there are $\delta>0$ and $s_0$ such that the following holds for $s\ge s_0$.
  Assume that $rs\leq n\leq(r+1/2)(s-1)$ and that $\G\subseteq\binom{[n]}r$ satisfies $\nu(\G)<s$.
  If some $(rs-1)$-set $Q$ satisfies
  \[
    \left|\binom Qr\setminus\G\right|\leq\delta n^r,
  \]
  then $|\G|\leq\binom{rs-1}r$.
  Equality holds only if $\G$ is the full clique on some $(rs-1)$-set.
\end{theorem}

The following elementary estimate gives the loss when a family with a small matching number has no cover of the same size.
\begin{lemma}
  \label{lin:sparse}
  Fix $r\geq2$.
  If $1\leq t=o(N)$ and $\G\subseteq\binom{[N]}r$ satisfies $\nu(\G)\leq t<\tau(\G)$, then
  \begin{equation}\label{lin:sparse-gap}
    |\G|\leq\binom Nr-\binom{N-t}r
    -(1-o(1))\binom{N-t}{r-1}.
  \end{equation}
\end{lemma}
\begin{proof}
  At a stage with $N_i$ vertices and matching bound $t_i$, delete any vertex of degree greater than $rt_i\binom{N_i-2}{r-2}$, together with the sets containing it.
  The remaining matching number is at most $t_i-1$.
  Indeed, a matching of size $t_i$ avoiding that vertex meets at most $rt_i\binom{N_i-2}{r-2}$ incident sets, so a disjoint incident set would extend it.

  The remaining family has no $(t_i-1)$-cover, since adjoining the deleted vertex would give a $t_i$-cover.
  Thus, the process stops after $q\leq t-1$ deletions, with $N'=N-q$ vertices and matching bound $t'=t-q\geq1$.
  The union of a maximum matching covers the remaining family, using at most $rt'$ vertices.
  Each has degree at most $rt'\binom{N'-2}{r-2}$, so the remaining family has size at most $r^2(t')^2\binom N{r-2}$.

  Adding back all possible sets meeting a deleted vertex gives
  \begin{align*}
    \binom Nr-\binom{N-t}r-|\G|
     & \geq\binom{N'}r-\binom{N-t}r-r^2(t')^2\binom N{r-2} \\
     & \geq t'\binom{N-t}{r-1}-r^2(t')^2\binom N{r-2}      \\
     & \geq t'\bigl(1-O_r(t/N)\bigr)\binom{N-t}{r-1}       \\
     & \geq(1-o(1))\binom{N-t}{r-1}.
  \end{align*}
  Here $t'\leq t=o(N)$ and $\binom N{r-2}/\binom{N-t}{r-1}=O_r(N^{-1})$.
\end{proof}

\cref{lin:value} assumes that the matching parameter $s$ is sufficiently large.
The next observation allows us to use the same bound when it is small.
\begin{corollary}\label{lin:all-L}
  For fixed $r\geq3$ and all sufficiently large $n$, every $\G\subseteq\binom{[n]}r$ with $\nu(\G)<s$ and $1\leq s\leq n/r$ satisfies $|\G|\leq\Phi(n,s,r)$.
\end{corollary}
\begin{proof}
  \cref{lin:value} applies to all $s$ above its fixed threshold.
  There are only finitely many remaining values.
  For $s=1$ the family is empty.
  For each remaining $s\geq2$, either an $(s-1)$-set covers $\G$, giving $|\G|\leq\binom nr-\binom{n-s+1}r$, or \cref{lin:sparse} with $t=s-1$ gives a strictly smaller bound for all sufficiently large $n$.
  Take the maximum of these finitely many thresholds.
\end{proof}

\subsection{Universal bounds}

In this section, we provide simple universal bounds on the size of a family without an $s$-matching and on the sum of sizes of families that do not contain a cross-matching.

The following lemma is due to Frankl \cite{F3}.
Its proof is a straightforward generalization of the proof of the Erd\H{o}s--Ko--Rado Theorem by the shifting method.
\begin{lemma}[Frankl~\cite{F3}] \label{l.frankl_shifting}
  Let $n \geq rs$.
  If $\G\subseteq\binom{[n]}r$ satisfies $\nu(\G)<s$, then
  \[
    |\G| \leq (s-1)\binom{n-1}{r-1}.
  \]
\end{lemma}

For our applications, it is more convenient to restate \cref{l.frankl_shifting} as a lower bound on the number of missing $r$-sets.

\begin{corollary}
  \label{cor:frankl_shifting modified}
  Let $\mathcal{F} \subseteq 2^{[n]}$ be a family without an $s$-matching, and let $r \geq 1, t \geq 0$ be integers such that $n = rs + t$.
  Then
  \[
    \left|\binom{[n]}{r} \setminus \mathcal{F}\right| \geq \left(1+\frac{t}{r}\right)\binom{n-1}{r-1}.
  \]
\end{corollary}

\begin{proof}
  By \cref{l.frankl_shifting} we have
  \[
    \left|\mathcal{F}_r\right| \leq (s-1)\binom{n-1}{r-1},
  \]
  and therefore
  \begin{align*}
    \left|\binom{[n]}{r} \setminus \mathcal{F}\right|
     & = \binom{n}{r} - \left|\mathcal{F}_{r}\right|\geq \binom{n}{r} - (s-1)\binom{n-1}{r-1}        \\
     & = \left(\frac{n}{r}-s+1\right)\binom{n-1}{r-1} = \left(1+\frac{t}{r}\right)\binom{n-1}{r-1}.\qedhere
  \end{align*}
\end{proof}

The next statement counts missing sets by averaging over disjoint choices.
\begin{lemma}\label{lin:links}
  Let $1\leq p\leq q$, $r\geq1$, and $|X|\geq rq$.
  Let $\mathcal B_1,\ldots,\mathcal B_q$ be subfamilies of $\binom Xr$.
  Suppose that there are no distinct indices $i_1,\ldots,i_p$ and pairwise disjoint sets $B_1,\ldots,B_p$ such that $B_j\in\mathcal B_{i_j}$ for every $1\leq j\leq p$.
  Then
  \begin{equation}\label{lin:links-count}
    \sum_{i=1}^q\left(\binom{|X|}r-|\mathcal B_i|\right)
    \geq(q-p+1)\binom{|X|}r.
  \end{equation}
\end{lemma}
\begin{proof}
  Choose $q$ uniformly distributed, ordered, pairwise disjoint $r$-sets $B_1,\ldots,B_q$ in $X$.
  At most $p-1$ indices satisfy $B_i\in\mathcal B_i$.
  Each $B_i$ is uniform in $\binom Xr$, so $\sum_i|\mathcal B_i|/\binom{|X|}r\leq p-1$.
\end{proof}

\subsection{Bounds on matchings and size shortfalls}

A \emph{competing family} is a family $\F\subseteq2^{[n]}$ satisfying
\begin{equation}\label{lin:competitor}
  \nu(\F)<s \text{ and } |\F|\geq\max\{|\PP|,|\HH^m|\}.
\end{equation}
For a family $\mathcal H$, let $L_{\mathcal H}=\sum_{i=0}^{m-1}|\mathcal H_i|$ count its members of size less than $m$.
We also write
\begin{equation}\label{lin:notation}
  \Sigma_{>m}=\sum_{i=m+1}^n\binom ni \text{ and }
  \Sigma_{<m}=\sum_{i=0}^{m-1}\binom ni.
\end{equation}
The candidate families have sizes $|\PP|=\Sigma_{>m}+|\PP_m|+L_{\PP}$ and $|\HH^m|=\Sigma_{>m}+\binom{m\ell-1}m$, where $|\PP_m|=\binom nm-\binom{n-\ell+1}m$.
For a competing family $\F$, let $M_{m+1}$ count its missing $(m+1)$-sets, and let $M_{\geq m+1}$ count all its missing sets of size at least $m+1$.
Then
\begin{equation}\label{lin:size-identity}
  |\F|=\Sigma_{>m}-M_{\geq m+1}+|\F_m|+L_{\F}.
\end{equation}
Since $\max\{|\PP|,|\HH^m|\}\geq\Sigma_{>m}+\Phi(n,\ell,m)$ and $L_{\F}\leq\Sigma_{<m}$, we have
\begin{equation}\label{lin:missing-upper}
  M_{\geq m+1}\leq|\F_m|+\Sigma_{<m}-\Phi(n,\ell,m).
\end{equation}
For $|E|\le m$, let $\eta_E=m+1-|E|$ be the \emph{size shortfall} of $E$.
The following lemma extends \cite[Lemma~11]{KSMore}.
\begin{lemma}\label{lin:restrictions}
  For all sufficiently large $s$, every competing family satisfies
  \begin{equation}\label{lin:bootstrap}
    \nu(\F_m)\leq\ell-1,\text{ }
    \Phi(n,\ell,m)-\Sigma_{<m}\leq|\F_m|\leq\Phi(n,\ell,m)
    \text{ and }M_{\geq m+1}\leq\Sigma_{<m}.
  \end{equation}
  Moreover, every matching $\mathcal J\subseteq\F$ of sets of size at most $m$ satisfies
  \begin{equation}\label{lin:shortfall}
    \sum_{E\in\mathcal J}\eta_E\leq\ell-1.
  \end{equation}
\end{lemma}
\begin{proof}
  Suppose first that $\nu(\F_m)=\ell+d$ with $d\geq0$.
  Since $\nu(\F)<s$, we have $d\leq c-1$.
  Let $X$ be the set of vertices left uncovered by a maximum matching in $\F_m$, so that
  \[
    N=|X|=n-m(\ell+d)=(m+1)(c-d)+d.
  \]
  A matching of size $c-d$ in $\F_{m+1}[X]$ would extend the chosen matching to an $s$-matching in $\F$.
  Applying \cref{cor:frankl_shifting modified} to $\F_{m+1}[X]$ with matching parameter $c-d$ gives
  \begin{equation}\label{lin:bootstrap-lower}
    M_{m+1}\geq\left(1+ \frac d{m+1}\right)
    \binom {N-1}{m}\geq\frac{d+m+1}{m+1}\binom{c+m-1}m.
  \end{equation}

  In the last inequality, we used $N= c + m(c-d)\geq c+m$.

  Apply \cref{lin:all-L} to the family $\mathcal{F}_m$.
  Since $\nu(\mathcal{F}_m) = \ell + d < \ell + d + 1$, it gives $|\F_m|\leq\Phi(n,\ell+d+1,m)$.
  Increasing the matching parameter by one increases each term in $\Phi$ by at most $m\binom n{m-1}$.
  Hence, \eqref{lin:missing-upper} gives
  \begin{equation}\label{lin:bootstrap-upper}
    M_{\geq m+1}\leq m(d+1)\binom n{m-1}+\Sigma_{<m}.
  \end{equation}
  The lower bound in \eqref{lin:bootstrap-lower} is $\Omega_{m,\varepsilon}((d+1)s^m)$, whereas \eqref{lin:bootstrap-upper} is $O_m((d+1)s^{m-1})$.
  This contradicts $M_{m+1}\leq M_{\geq m+1}$.
  Thus, $\nu(\F_m)\leq\ell-1$.
  \cref{lin:all-L}, now with matching parameter $\ell$, and \eqref{lin:missing-upper} give the remaining bounds in \eqref{lin:bootstrap}.

  For the shortfall bound, take an inclusion-minimal matching $\mathcal J\subseteq\F$ of sets of size at most $m$ with total shortfall at least $\ell$.
  Since $1\leq \eta_E\leq m+1$, it has $q\leq\ell$ members and total shortfall $\ell+t$, where $0\leq t\leq m$.
  Let $X=[n]\setminus V(\mathcal J)$ be the set of unused vertices, so that
  \begin{equation}\label{lin:shortfall-balance}
    |X|=n-\sum_{E\in\mathcal J}|E|=(m+1)(s-q)+t.
  \end{equation}
  A matching of size $s-q$ in $\F_{m+1}[X]$ would extend $\mathcal J$ to an $s$-matching in $\F$.
  Applying \cref{cor:frankl_shifting modified} to $\F_{m+1}[X]$ and using $s-q\ge c$, we obtain
  \[ M_{m+1}\geq
    \left(1 + \frac{t}{m+1} \right)\binom{(m+1)(s-q)+t-1}{m}
    \geq\binom{(m+1)c-1}m=\Omega_{m,\varepsilon}(s^m).
  \]

  This contradicts \eqref{lin:bootstrap}, since $M_{m+1}\leq M_{\geq m+1}\leq\Sigma_{<m}=O_m(s^{m-1})$.
\end{proof}

\subsection{The excess below layer $m$}

Kupavskii and Sokolov~\cite[Lemma~10]{KSMore} use a binomial estimate to compare gains in the lower layers with losses on layer $m$.
In the cover case, we need an upper bound on the excess $L_{\F}-L_{\PP}$.

\begin{lemma}\label{lin:lower-margin}
  For all sufficiently large $s$, every competing family satisfies
  \begin{equation}\label{lin:star-margin}
    L_{\F}-L_{\PP}
    \leq\binom{n-\ell+1}{m-1}-\frac1{4m}\binom{n}{m-1}.
  \end{equation}
  In particular,
  \[
    L_{\F}-L_{\PP}
    \leq\left(1-\frac1{4m}\right)\binom{n-\ell+1}{m-1}
    <\binom{n-\ell-m+2}{m-1}.
  \]
\end{lemma}
\begin{proof}
  Each $(m-1)$-element set has size shortfall two, so \eqref{lin:shortfall} gives $\nu(\F_{m-1})\leq\lfloor(\ell-1)/2\rfloor$.
  Frankl's standard matching bound \cite[Lemma~7]{KSMore} therefore gives
  \[
    |\F_{m-1}|\leq
    \left\lfloor\frac{\ell-1}{2}\right\rfloor\binom{n-1}{m-2}.
  \]
  Its ground-set condition holds since $n\geq(m-1)(\lfloor(\ell-1)/2\rfloor+1)$.
  Set $x=(\ell-1)/n$, so $0\leq x<1/m$.
  Sets of size at most $m-2$ contribute $O_m(n^{m-2})$ to $L_{\F}$, and hence
  \[
    \frac{L_{\F}}{\binom{n}{m-1}}
    \leq\frac{(m-1)x}{2}+O_m(n^{-1}).
  \]
  The $(m-1)$-element members of $\PP(A)$ are precisely those meeting $A$ in at least two points.
  Subtracting the sets meeting $A$ in zero or one point, and again accounting for the smaller layers, we get
  \[
    \frac{L_{\PP}}{\binom{n}{m-1}}
    =1-(1-x)^{m-1}-(m-1)x(1-x)^{m-2}+O_m(n^{-1}).
  \]
  Also,
  \[
    \frac{\binom{n-\ell+1}{m-1}}{\binom{n}{m-1}}
    =(1-x)^{m-1}+O_m(n^{-1}).
  \]
  Combining these estimates, and using that $(m-1)x(1-x)^{m-2}$ is increasing on $[0,1/m]$, gives
  \begin{align*}
    \frac{L_{\PP}+\binom{n-\ell+1}{m-1}-L_{\F}}
    {\binom{n}{m-1}}
     & \geq1-(m-1)x(1-x)^{m-2}-\frac{(m-1)x}{2}+O_m(n^{-1}) \\
     & \geq1-\left(\frac{m-1}{m}\right)^{m-1}
    -\frac{m-1}{2m}+O_m(n^{-1})                             \\
     & \geq\frac1{2m}-O_m(n^{-1}).
  \end{align*}
  The last inequality follows from $\left(1+\frac1{m-1}\right)^{m-1}>2$ for $m\geq3$.
  This proves \eqref{lin:star-margin}.

  The first consequence follows from $\binom n{m-1}\geq\binom{n-\ell+1}{m-1}$.
  Also,
  \[
    \binom{n-\ell+1}{m-1}-\binom{n-\ell-m+2}{m-1}
    =O_m(n^{m-2}),
  \]
  whereas $\frac{1}{4m}\binom{n-\ell+1}{m-1}=\Theta_m(n^{m-1})$.
  This proves the strict inequality for sufficiently large $s$.
\end{proof}

\subsection{Cross-dependence and removal of high-degree vertices in the cover case}

\begin{proposition}
  \label{lin:exact-cover}
  For all sufficiently large $s$, if a competing family has $\tau(\F_m)\leq \ell-1$, then $\F=\PP(A)$ for some $(\ell-1)$-set $A$, and $|\PP|=\max\{|\PP|,|\HH^m|\}$.
\end{proposition}

\begin{proof}
  Choose an $(\ell-1)$-set $A$ covering $\mathcal F_m$, enlarging a smaller cover if necessary, and set
  \[
    M_A=|\mathcal S_m(A)\setminus\mathcal F_m|
    =|\PP_m|-|\mathcal F_m|.
  \]
  By \eqref{lin:size-identity} and $|\mathcal F|\geq|\mathcal P|$,
  \begin{equation}\label{lin:covered-size-new}
    L_{\mathcal F}-L_{\mathcal P}\geq M_A+M_{\geq m+1}.
  \end{equation}

  Suppose that $E\in\mathcal F\setminus\mathcal P(A)$ has size strictly smaller than $m$.
  Then it satisfies $|E|+|E\cap A|\leq m$.
  Write $a=|E\cap A|$.
  Then $a<\eta_E\leq\ell-1$, where the second inequality follows from \eqref{lin:shortfall}.
  Set $X=[n]\setminus(A\cup E)$, and for each $v\in A\setminus E$ let
  \[
    \mathcal B_v=
    \left\{W\in\binom{X}{m-1}:\{v\}\cup W\in\mathcal F_m\right\}.
  \]
  There cannot be $\ell-\eta_E$ pairwise disjoint sets chosen from different families $\mathcal B_v$, since adjoining their distinct vertices $v$ and including $E$ would give a matching in $\mathcal F$ with total size shortfall $(\ell-\eta_E)+\eta_E=\ell$, contrary to \eqref{lin:shortfall}.
  We apply \cref{lin:links} to these $|A\setminus E|=\ell-1-a$ families.
  Its hypotheses hold since $1\leq\ell-\eta_E\leq\ell-1-a$ and
  \begin{equation}\label{lin:cover-balance-new}
    |X|-(m-1)(\ell-1-a)=(m+1)c+\eta_E-1+ma>0.
  \end{equation}

  Each $W\in\binom{X}{m-1}\setminus\mathcal B_v$ gives a missing $m$-set $\{v\}\cup W$ meeting $A$ exactly at $v$.
  These sets are distinct for different choices of $v$ and $W$, and are all counted by $M_A$.
  Thus, \cref{lin:links} gives
  \[
    \begin{aligned}
      M_A
       & \geq \sum_{v\in A\setminus E}
      \left(\binom{|X|}{m-1}-|\mathcal B_v|\right)
      \geq (\eta_E-a)\binom{|X|}{m-1}       \\
       & \geq \binom{n-\ell-m+2}{m-1}
      > L_{\mathcal F}-L_{\mathcal P}.
    \end{aligned}
  \]
  Here $\eta_E-a\geq1$, $|X|\geq n-\ell-m+2$, and the strict inequality is \cref{lin:lower-margin}.
  This contradicts \eqref{lin:covered-size-new}.

  Hence, every member of $\mathcal F$ of size less than $m$ belongs to $\mathcal P(A)$.
  Every $m$-element member meets $A$, and all sets of size at least $m+1$ belong to $\mathcal P(A)$.
  Therefore, $\mathcal F\subseteq\mathcal P(A)$.
  Together with $|\mathcal F|\geq\max\{|\mathcal P|,|\mathcal H^m|\}\geq|\mathcal P|$, this gives both conclusions.
\end{proof}

\begin{proposition}
  \label{lin:recover-cover}
  If a competing family $\F$ satisfies $|\mathcal S_m(A)\setminus\F_m|=o(n^m)$ for some $A\subseteq[n]$ with $|A|=\ell-1$, then, for all sufficiently large $s$, $\F$ is a copy of $\PP$, and $|\PP|=\max\{|\PP|,|\HH^m|\}$.
\end{proposition}
\begin{proof}
  Suppose that $\tau(\F_m)>\ell-1$.
  For $v\in A$, let $a(v)$ count the missing $m$-sets containing $v$.
  Then
  \[
    \sum_{v\in A}a(v)
    \leq m|\mathcal S_m(A)\setminus\F_m|=o(n^m).
  \]
  Set $\gamma_n=\binom{n-1-m(\ell-1)}{m-1}$, let $Z=\{v\in A:a(v)\geq\gamma_n\}$, and write $z=|Z|$.
  Since $n-1-m(\ell-1)=(m+1)c+m-1\geq\varepsilon n$, we have $\gamma_n=\Theta(n^{m-1})$, and hence $z=o(n)$.

  Delete the vertices of $A\setminus Z$.
  The remaining family $\mathcal J$ has $N=n-\ell+1+z$ vertices and $\nu(\mathcal J)\leq z$.
  Otherwise, return vertices of $A\setminus Z$ one by one.
  Starting with a matching of size $z+1$ in $\mathcal{J}$, we extend it at each step by a disjoint set containing the returned vertex.
  After returning $j$ vertices ($0\leq j\leq\ell-2-z$), the matching has size $z + 1 + j$ and covers $m(z + 1 + j)$ of the $n - \ell + 1 + z + j$ currently present vertices.
  Thus, before returning the next vertex $v\in A\setminus Z$,
\[n - (\ell - 1 - z - j) - m(z + 1 + j) \geq n - 1 - m(\ell -1)\]
vertices other than $v$ remain uncovered, so at least $\gamma_n$ sets of size $m$ contain $v$ and avoid all vertices of the current matching.
Since $a(v) < \gamma_n$, at least one such set belongs to $\mathcal{F}_m$.
After returning all vertices of $A \setminus Z$, we get an $\ell$-matching in $\mathcal{F}_m$, contradicting \cref{lin:restrictions}.

  The family $\mathcal J$ has no $z$-cover, since adjoining the deleted vertices would give an $(\ell-1)$-cover of $\F_m$.
  In particular, $z\geq1$.
  Since $z=o(N)$ and $N-z=n-\ell+1$, \cref{lin:sparse} gives
  \[
    |\mathcal J|\leq\binom Nm-\binom{n-\ell+1}m
    -(1-o(1))\binom{n-\ell+1}{m-1}.
  \]
  Adding back at most $\binom nm-\binom Nm$ sets meeting the deleted vertices, we obtain
  \begin{equation}\label{lin:lost-star}
    |\PP_m|-|\F_m|
    \geq(1-o(1))\binom{n-\ell+1}{m-1}
    >L_{\F}-L_{\PP}.
  \end{equation}
  The strict inequality follows from \cref{lin:lower-margin}, since $1 - \frac{1}{4m}$ is a constant strictly less than $1$.
  But \eqref{lin:size-identity} now gives
  \[
    |\F|-|\PP|
    =|\F_m|-|\PP_m|+L_{\F}-L_{\PP}-M_{\geq m+1}<0,
  \]
  contrary to the competing-family assumption.
  Thus, $\tau(\F_m)\leq\ell-1$ for all sufficiently large $s$, and \cref{lin:exact-cover} gives both conclusions.
\end{proof}

\subsection{The clique case}

We next show that a competing family whose $m$-element layer is close to a clique must be isomorphic to $\HH^m$.

\begin{proposition}\label{lin:clique-case}
  Fix $R_0\in(m,m+1/2)$.
  Suppose that $n\leq R_0(\ell-1)$ and that a competing family $\F$ satisfies $\bigl|\binom Qm\setminus\F_m\bigr|=o(n^m)$ for some $(m\ell-1)$-set $Q\subseteq[n]$.
  Then, for all sufficiently large $s$, $\F$ is a copy of $\HH^m$, and $|\HH^m|=\max\{|\PP|,|\HH^m|\}$.
\end{proposition}
\begin{proof}
  First, we will prove by contradiction that $\F$ does not contain sets with size less than $m$.
  Suppose that $E\in\F$ has size $j<m$, so that $\eta_E=m+1-j$.
  By \eqref{lin:shortfall}, the family
  \[
    \mathcal G_E=\{F\in\F_m:F\cap E=\emptyset\}
  \]
  has matching number at most $\ell-\eta_E-1$.
  Indeed, $\ell-\eta_E$ disjoint members, together with $E$, would have total size shortfall $\ell$.

  We apply \cref{lin:near-clique} to $\mathcal G_E$ on $[n]\setminus E$ with $\ell-\eta_E$ in place of $s$.
  Let us check that its conditions are satisfied.
  Since $n\leq R_0(\ell-1)$ implies $\ell=\Omega_m(s)$, we have $\ell-\eta_E\geq s_0$ for all sufficiently large $s$, and
  \begin{align*}
    n-j-m(\ell-\eta_E)=(m+1)c+m\eta_E-j>0, \\
    \frac{n-j}{\ell-\eta_E-1} \leq R_0 + \frac{\eta_E R_0 - j}{\ell-\eta_E-1} = R_0+O_m(\ell^{-1})<m+\frac12.
  \end{align*}
  Also, $Q\setminus E$ contains a set $Q'$ of size $m(\ell-\eta_E)-1$, since $|E\cap Q|\leq j<m\eta_E$.
  Every $m$-set in $Q'$ avoids $E$, so
  \[
    \left|\binom{Q'}m\setminus\mathcal G_E\right|
    \leq\left|\binom Qm\setminus\F_m\right|
    =o(n^m)=o((n-j)^m).
  \]
  The theorem therefore gives $|\mathcal G_E|\leq\binom{m\ell-m\eta_E-1}m$.
  Adding all possible $m$-sets meeting $E$, we obtain
  \begin{equation}\label{lin:residual-bound}
    |\F_m|\leq\binom nm-\binom{n-j}m+\binom{m\ell-m\eta_E-1}m.
  \end{equation}

  The deficit from $\binom{m\ell-1}m$ is larger than all the smaller layers combined.
  Expanding the binomial coefficients in \eqref{lin:residual-bound} and using $\ell/n\geq1/R_0$, we get
  \begin{align*}
    \frac{|\F_m|+\Sigma_{<m}-\binom{m\ell-1}m}{\binom n{m-1}}
      & \leq \frac{\left(\binom nm-\binom{n-j}m\right) + \Sigma_{<m} + \left(\binom{m\ell-m\eta_E-1}m - \binom{m\ell-1}m \right)}{\binom n{m-1}} \\
     &= \frac{j\binom{n}{m-1} + \binom{n}{m-1} - m\eta_E\binom{m\ell}{m-1} + O_m(n^{m-2}) }{\binom n{m-1}}                                 \\
      & \leq j+1-m\eta_E\left(\frac m{R_0}\right)^{m-1}+O_m(n^{-1}).
  \end{align*}

  Since $\eta_E=m+1-j$ and $0\leq j<m$, we have $m\eta_E-2(j+1)=(m+2)(m-1-j)\geq0$.
  Since $R_0<m+1/2$, we also have $(R_0/m)^{m-1}<(1+1/(2m))^{m-1}<e^{1/2}<2$.
  Consequently,
  \[
    j+1-m\eta_E\left(\frac m{R_0}\right)^{m-1}
    \leq-(j+1)\left[2\left(\frac m{R_0}\right)^{m-1}-1\right].
  \]
  The bracket is a fixed positive constant and $j+1\geq1$, so the $O_m(n^{-1})$ error does not change the sign for sufficiently large $n$.
  By \eqref{lin:size-identity},
  \[
    |\F|\leq\Sigma_{>m}+|\F_m|+\Sigma_{<m}
    <\Sigma_{>m}+\binom{m\ell-1}m=|\HH^m|,
  \]
  contrary to \eqref{lin:competitor}.
  Thus, $\F$ has no members of size less than $m$.

  Now apply \cref{lin:near-clique} directly to $\F_m$, with matching parameter $\ell$.
  The bound on the matching number is given by \eqref{lin:bootstrap}, and the size of the ground set satisfies $m\ell\leq n\leq R_0(\ell-1)<(m+1/2)(\ell-1)$.
  The given set $Q$ has size $m\ell-1$ and satisfies the required bound on the number of missing sets.
  Hence, $|\F_m|\leq \binom{m\ell-1}m$, and
  \[
    |\HH^m|\leq|\F|
    =\Sigma_{>m}-M_{\geq m+1}+|\F_m|
    \leq\Sigma_{>m}+\binom{m\ell-1}m=|\HH^m|.
  \]
  Equality holds throughout.
  Thus, $M_{\geq m+1}=0$ and $|\F_m|=\binom{m\ell-1}m$.
  The equality case in \cref{lin:near-clique} shows that $\F_m$ is a full clique on $m\ell-1$ vertices.
  Consequently, $\F$ is a copy of $\HH^m$, and the assumption that $\F$ is a competing family implies $|\HH^m|=\max\{|\PP|,|\HH^m|\}$.
\end{proof}

\subsection{Completion of the linear-range theorem}

\begin{proof}[Proof of \cref{thm:linear}]
  We need to show that every competing family is a copy of a candidate attaining $\max\{|\PP|,|\HH^m|\}$ for all sufficiently large $s$.
  Fix $R_0\in(\rho_m,m+1/2)$, which is possible by \eqref{lin:rho}, and let $\F\subseteq2^{[n]}$ be a competing family.
  By \cref{lin:restrictions}, we have $\nu(\F_m)<\ell$ and 
  \[
    |\F_m|\geq\Phi(n,\ell,m)-\Sigma_{<m}
    =\Phi(n,\ell,m)-o(n^m).
  \]
  Since $n\geq m\ell$, we may apply \cref{lin:stability} to $\F_m$ with matching parameter $\ell$.

  In its first alternative, we have $|\mathcal S_m(A)\setminus\F_m|=o(n^m)$ for some $(\ell-1)$-set $A$.
  \cref{lin:recover-cover} then shows that $\F$ is a copy of $\PP$ and $|\PP|=\max\{|\PP|,|\HH^m|\}$.
  In the second alternative, $n\leq(\rho_m+o(1))(\ell-1)\leq R_0(\ell-1)$ for sufficiently large $s$, and $|\binom Qm\setminus\F_m|=o(n^m)$ for some $(m\ell-1)$-set $Q$.
  \cref{lin:clique-case} shows that $\F$ is a copy of $\HH^m$ and $|\HH^m|=\max\{|\PP|,|\HH^m|\}$.

\end{proof}

\section{Declaration of generative AI use}\label{sec:AI}

In this manuscript, we used generative AI (ChatGPT) to help simplify proofs and polish the language.
Before the preprint by Chi, Sun and Wang~\cite{CSW} appeared, two of the authors had already established a stronger form of \cref{thm:sublinear} in an unpublished manuscript of about 50 pages without any use of AI.
With the assistance of ChatGPT, we simplified and substantially shortened that argument for the present paper, in particular by eliminating an intermediate reduction step.
When the preprint~\cite{CSW} appeared, we realized that we had all the ingredients needed to resolve the Erd\H{o}s--Kleitman problem in the linear range.
We used ChatGPT to help compose the proof of \cref{thm:linear}.
We have carefully edited the manuscript and independently verified every argument.
We take full responsibility for the correctness and content of the paper.

\appendix
\section{Proof of \texorpdfstring{\cref{clm:critical-comparison}}{Claim \ref{clm:critical-comparison}}}\label{app:critical-comparison}

We use the notation and assumptions of \cref{subsec:global-stability}, with $c/s^{k/(k+1)}\to\lambda>0$ and $d/c\to\theta$.
For $1\leq h\leq L_k$ and $B\subseteq[n]$, write $\mathcal X_h(B)=\binom{B}{p_h}\times\binom{[n]\setminus B}{q_h}$ for the family of $(m+h)$-sets with exactly $q_h$ elements outside $B$, so that $\mathcal X_h=\mathcal X_h(S)$.

\medskip
\noindent\textbf{Proof of \textup{(i)}.}
By \eqref{eq:models-H}, an $(m+h)$-set with $h\geq1$ lies outside $\mathcal{H}^k(m,s,\ell;[a_k])$ exactly when it has at least $q_h$ elements outside $[a_k]$, which requires $h\leq L_k$.
Using $a_k\sim ms$ and $n-a_k=(k+1)c+1$ gives
\[
  \frac{|\mathcal X_h([a_k])|}{C_0cs^{m-1}}
  =\frac{\binom{a_k}{p_h}\binom{(k+1)c+1}{q_h}}{C_0cs^{m-1}}
  =\alpha_ht_k^h+o(1)=\beta_h x_\lambda^h+o(1).
\]
The types with more than $q_h$ elements outside $[a_k]$ contribute only $o(cs^{m-1})$ in total, by \eqref{eq:left-type-estimates} and $t_k=O(1)$.
The $m$-layer of $\mathcal H^k(m,s,\ell;[a_k])$ has size $\binom{a_k}{m}$, so summing the contributions above layer $m$ gives $\sum_{h=1}^{L_k}\beta_h x_\lambda^h=\Psi(x_\lambda)$ for the first limit in part~\textup{(i)}.

For $\mathcal{H}^{k+1}(m,s,\ell;[a_{k+1}])$, the $m$-sets are exactly the $m$-subsets of $[a_{k+1}]$, and \eqref{eq:center-layer-loss} gives $\binom{a_k}m-\binom{a_{k+1}}m=(C_0+o(1))cs^{m-1}$.
If $k+1<m$, then summing the cardinality bound in \eqref{eq:left-type-estimates} with index $k+1$ and center $[a_{k+1}]$ gives $o(cs^{m-1})$ missing sets above layer $m$, since $t_{k+1}=t_kc/s\to0$.
If $k+1=m$, then all sets above layer $m$ are present in $\mathcal H^m(m,s,\ell;[a_m])$.
Thus, the loss in layer $m$ gives the second limit in part~\textup{(i)}.

Finally, when we replace the center $[a_k]$ by $S$, we have $|S|/a_k\to1$ and
\[
  \frac{|T|}{n-a_k}=\frac{(k+1)c+1+d}{(k+1)c+1}\to1+\frac{\theta}{k+1}.
\]
Since each member of $\mathcal X_h$ uses $p_h$ elements of $S$ and $q_h$ elements of $T$, the same binomial count as for $\mathcal X_h([a_k])$ gives
\[
  \frac{|\mathcal X_h|}{C_0cs^{m-1}}
  =\beta_h x_\lambda^h\left(1+\frac{\theta}{k+1}\right)^{q_h}+o(1).
\]
This proves part~\textup{(i)}.

\medskip
\noindent\textbf{Proof of \textup{(ii)}.}
Fix $1\leq h\leq L_k$.
Since $q_h=(k+1)h+1$ and $1+\theta/(k+1)>0$, a direct calculation gives
\[
  \left(1-\frac{\theta q_h}{k+1+\theta}\right)_+
  \left(1+\frac{\theta}{k+1}\right)
  =\left(\frac{(k+1)(1-h\theta)}{k+1+\theta}\right)_+
  \left(1+\frac{\theta}{k+1}\right)
  =(1-h\theta)_+.
\]
By Bernoulli's inequality, we have $(1+\theta/(k+1))^{(k+1)h}\geq1+h\theta$.
Since $q_h-1=(k+1)h$ and $(1-h\theta)_+\geq0$, multiplying these two relations yields
\[
  \begin{aligned}
    \left(1-\frac{\theta q_h}{k+1+\theta}\right)_+
    \left(1+\frac{\theta}{k+1}\right)^{q_h}
     & =(1-h\theta)_+\left(1+\frac{\theta}{k+1}\right)^{(k+1)h} \\
     & \geq(1-h\theta)_+(1+h\theta)
     =(1-h^2\theta^2)_+.
  \end{aligned}
\]
This proves part~\textup{(ii)}.

\medskip
\noindent\textbf{Proof of \textup{(iii)}.}
Write $(x)_j$ for the falling factorial $x(x-1)\cdots(x-j+1)$.
Since $C_0=m^{m-1}/(m-1)!$ and $m-1-p_h=kh$, we have
\[
  \alpha_h
  =\frac{(m-1)_{kh}}{m^{kh}}
  \frac{(k+1)^{q_h}}{q_h!}.
\]
For $1\leq h<L_k$, dividing $\alpha_{h+1}$ by $\alpha_h\alpha_1$ and using $(m-1-kh)_k\leq(m-1)_k$, we obtain
\[
  \frac{\beta_{h+1}}{\beta_h}
  \leq
  \frac{(k+2)!}
  {(k+1)\prod_{j=2}^{k+2}((k+1)h+j)}
  \leq
  \frac1{k+1}\prod_{j=1}^{k+1}\frac{j+1}{k+j+2}
  <\frac14.
\]
For the last inequality, the first factor in the product is $2/(k+3)\leq1/2$, each remaining factor is less than one, and $k+1\geq2$.
Since $(h+1)^2\leq4h^2$, the quantities $h^2\beta_h$ are nonincreasing in $h$.
The result follows since $\beta_1=1$ by definition and all $\beta_h$ are positive.

\end{document}